\documentclass[11pt,a4paper]{article}
\usepackage[T1]{fontenc}
\usepackage{lmodern}
\usepackage[margin=28mm]{geometry}
\usepackage{amsmath,amssymb,amsthm,mathtools}
\usepackage{microtype}
\usepackage{needspace}
\usepackage{enumitem,booktabs,longtable,array}
\usepackage{xcolor}
\usepackage[colorlinks=true,linkcolor=blue!45!black,citecolor=blue!45!black,urlcolor=blue!45!black]{hyperref}
\hypersetup{pdfauthor={Tian Huang},pdftitle={Effective geodesic statistics and spectral fluctuations on Weil-Petersson random surfaces},pdfsubject={Quantitative spectral central limit theorem and comparison of geodesic moments},pdfkeywords={Weil-Petersson measure, hyperbolic surfaces, central limit theorem, Wasserstein distance}}
\numberwithin{equation}{section}
\newtheorem{theorem}{Theorem}[section]
\newtheorem{proposition}[theorem]{Proposition}
\newtheorem{lemma}[theorem]{Lemma}
\newtheorem{corollary}[theorem]{Corollary}
\theoremstyle{definition}

\theoremstyle{remark}

\newcommand{\R}{\mathbb R}

\DeclareMathOperator{\supp}{supp}
\setlist{itemsep=3pt,topsep=5pt}
\allowdisplaybreaks[2]
\title{Effective geodesic statistics and spectral fluctuations on Weil--Petersson random surfaces}
\author{Tian Huang}
\date{}
\begin{document}
\maketitle
\begin{abstract}
We study smoothed Laplace eigenvalue counts on closed hyperbolic surfaces of
genus $g$ sampled from Weil--Petersson measure. Fix a spectral parameter
$\tau>0$ and a nonzero real even Schwartz function with compactly supported
Fourier transform. For every deterministic $L=L(g)\to\infty$ with $L=o(\log
g)$, the centered and normalized count at scale $1/L$ near $\tau$ converges
to the standard normal law in $1$-Wasserstein distance at rate
$O(\sqrt{L/\log g}+1/L)$. Shifting the center to $\tau+b/L$ on the same
random surface yields a stationary Gaussian limit in $1$-Wasserstein
distance on $C(I)$ for every compact interval $I$ of shifts $b$. The proof
compares weighted factorial moments of simple closed geodesic lengths with
their Poisson counterparts as the order and length cutoff grow. We also
prove a central limit theorem for weighted counts of prime geodesics and
their iterates with norms in $(X,X+H]$ when $X\to\infty$, $\log X=o(\log
g)$, $1\le H\le X$ and $H/\log X\to\infty$.
\end{abstract}
\tableofcontents

\section{Introduction and main results}\label{sec:intro}

Rudnick and Wigman \cite{RW23} proved a central limit theorem for smoothed eigenvalue counts on Weil--Petersson random surfaces. They first let the genus $g$ tend to infinity with the spectral window fixed and then let the window shrink. Their proof uses the Poisson limit of Mirzakhani and Petri \cite{MP19} for geodesic lengths.

Here the window shrinks as $g$ grows. Write $\lambda_j=\tfrac14+r_j^2$ for the Laplace eigenvalues. Fix $\tau,B>0$ and a nonzero real even Schwartz function $f$ with $\supp\widehat f\subset[-B,B]$. For a window of scale $L^{-1}$ centered at $r=\tau$, Theorem~\ref{thm:spectral} bounds the $1$-Wasserstein distance between the law of the centered and normalized statistic in \eqref{eq:spectral-statistic} and $N(0,1)$ by $C_{f,\tau,B}(\sqrt{L/\log g}+L^{-1})$. The bound holds for all sufficiently large $g$ along every deterministic sequence $L=L(g)\to\infty$ with $L=o(\log g)$.

On a single random surface, vary the center as $\tau+b/L$. On each compact interval $I$ of shifts $b$, the resulting process converges to a stationary Gaussian process in $1$-Wasserstein distance on $C(I)$ with the supremum norm (Theorem~\ref{thm:process}).

The Selberg trace formula connects the window scale to geodesic lengths. The Fourier transform of $f(L(r-\tau))+f(L(r+\tau))$ is supported in $[-BL,BL]$, so the $k$th iterate of a primitive geodesic $\gamma$ of length $\ell_\gamma$ contributes only if $k\ell_\gamma\le BL$. When $L=o(\log g)$, the contribution of non-simple primitive geodesics and their iterates tends to zero in $L^1$ by \eqref{sp:nonsimple-weighted}.

To obtain a rate, we approximate Lipschitz functions by polynomials of increasing degree on expanding intervals. We therefore need moment estimates that allow both the order and the length cutoff to grow. Theorem~\ref{thm:factorial} compares weighted factorial moments of simple geodesic lengths with their Poisson counterparts. We count primitive simple closed geodesics without orientation. The sum runs over ordered tuples of distinct geodesics, including tuples with an intersecting pair. The error bound is explicit in the tuple size $r$ and individual length cutoff $R$, and the genus threshold is polynomial in $r$ and $R$.

\subsection{Model and conventions}\label{sec:conventions}

Let $X_g$ be sampled from normalized Weil--Petersson measure on the moduli space $\mathcal M_g$ of closed, connected, oriented hyperbolic surfaces of genus $g\ge2$, and write $\mathbb E_g$ for expectation. List the Laplace eigenvalues with multiplicity as
\[
\lambda_j=\tfrac14+r_j^2,\qquad j\ge0.
\]
Choose either square root $r_j$ of $\lambda_j-\tfrac14$. We retain the purely imaginary parameters for $\lambda_j<1/4$. For $f$ and $B$ as above, write $F=\widehat f\in C_c^\infty(\R)$, with $\supp F\subset[-B,B]$. We use the Fourier convention
\begin{equation}\label{eq:fourier}
\widehat f(u)=\frac1{2\pi}\int_{\R}f(r)e^{-iur}\,dr,
\qquad
f(z)=\int_{\R}\widehat f(u)e^{iuz}\,du.
\end{equation}
The latter formula defines the entire extension. For $L\ge2$ and $\tau>0$ set
\begin{equation}\label{eq:spectral-statistic}
\begin{gathered}
S_{g,L,\tau}
=\sum_{j\ge0}\bigl[f(L(r_j-\tau))+f(L(r_j+\tau))\bigr],\\
\sigma_f^2=4\int_0^\infty uF(u)^2\,du,
\quad
\mathsf X_{g,L,\tau}=\frac{S_{g,L,\tau}-\mathbb E_gS_{g,L,\tau}}{\sigma_f}.
\end{gathered}
\end{equation}
We take $\sigma_f>0$. With this normalization the limiting Gaussian has variance one. Changing the sign of $r_j$ interchanges the two terms in brackets. For purely imaginary $r_j$ they are complex conjugates, since $f$ is even and $f(\bar z)=\overline{f(z)}$. Proposition~\ref{sp:trace} proves integrability of $S_{g,L,\tau}$.

Unless otherwise stated, we sum over primitive \emph{unoriented} closed geodesics. Write $\ell_\gamma$ for the length of $\gamma$ and $\mathcal C_{\mathrm{simp}}(X)$ for the simple closed geodesics on $X$, both separating and nonseparating.

Let $\Pi$ be a Poisson random measure on $(0,\infty)$ with intensity $\nu$ given below. We use the same $\Pi$ for all weights and assume they are Borel measurable. For a bounded weight $v\colon(0,\infty)\to\R$ supported in $(0,R]$ for some $R>0$, write $\|v\|_\infty=\sup_{x>0}|v(x)|$ and set
\begin{equation}\label{eq:geometric-variables}
\begin{split}
\rho(x)&=\frac{2\sinh^2(x/2)}{x},\qquad \nu(dx)=\rho(x)\,dx,\\
Y_g(v)&=\sum_{\gamma\in\mathcal C_{\mathrm{simp}}(X_g)}v(\ell_\gamma),\qquad
Z_g(v)=Y_g(v)-\mathbb E_gY_g(v),\\
P(v)&=\int v\,d\Pi,\qquad Z_P(v)=\int v\,(d\Pi-d\nu).
\end{split}
\end{equation}
Corollary~\ref{prop:onepoint} identifies $\rho$ as the limiting density of the expected counting measure of simple geodesic lengths. For $g\ge2$ all four variables in \eqref{eq:geometric-variables} have moments of every order. Indeed, $|Y_g(v)|\le205(2g-2)e^R\|v\|_\infty$ by \cite[Lemma~2.2]{AMI} and $\Pi((0,R])$ is Poisson with finite mean.

For $L\ge2$, $\tau\in\R$ and $x>0$, define the geodesic weight $W_{L,\tau}$ in the trace formula and its truncation $w_{L,\tau}$ by
\begin{equation}\label{eq:kernel-definition}
W_{L,\tau}(x)=\frac{2x}{L}\sum_{k\ge1}
\frac{F(kx/L)\cos(k\tau x)}{\sinh(kx/2)},\qquad
w_{L,\tau}(x)=\chi(x/a_L)W_{L,\tau}(x),\qquad a_L=e^{-L}.
\end{equation}
Here $\chi$ is a fixed smooth function with $0\le\chi\le1$, equal to zero on $[0,1]$ and to one on $[2,\infty)$. The factor $F(kx/L)$ restricts the iterate length to $kx\le BL$. For $0<x\le1$, Lemma~\ref{lem:kernel} bounds $|W_{L,\tau}(x)|$ by a constant times $(1-\log x)/L$. The cutoff $\chi(x/a_L)$ removes all iterates of geodesics of primitive length $x\le e^{-L}$, so the truncated weight $w_{L,\tau}$ is uniformly bounded.

For fixed $\tau>0$, the truncated sum over simple geodesics in the centered trace formula \eqref{sp:centered-trace} is $Z_g(w_{L,\tau})$. When $L\to\infty$ and $L=o(\log g)$, the proof of Proposition~\ref{prop:restoration} gives $\mathbb E_g|\mathsf X_{g,L,\tau}-Z_g(w_{L,\tau})/\sigma_f|\to0$.

For laws with finite first moments on a normed space, the $1$-Wasserstein distance $W_1$ is the supremum of the absolute difference of expectations over real-valued $1$-Lipschitz functions. We write $W_{1,2}$ on $\R^d$ with the Euclidean norm and $W_{1,\infty}$ on $C(I)$ with the supremum norm.

\subsection{Moment comparison and its applications}

In $\prod_iY_g(v_i)$, group indices assigned to the same geodesic and multiply their weights. For each partition, Theorem~\ref{thm:factorial} compares the expected sum over distinct geodesics with its Poisson counterpart. Corollary~\ref{prop:onepoint} controls the difference between the means used for centering.

\begin{theorem}[Comparison of centered mixed moments]
\label{thm:centered}
There is a universal constant \(C>1\) with the following property.
Fix an integer \(m\ge2\) and \(R>0\). Let \(v_1,\ldots,v_m\) be bounded
real-valued Borel functions supported in \((0,R]\).  Write
\(a_i=\|v_i\|_\infty\).  If
\begin{equation}
 g\ge [C(m+1)(R+1)]^C,
 \label{prob:centered-gate}
\end{equation}
then the centered mixed moments satisfy
\begin{equation}
 \left|
 \mathbb E_g\prod_{i=1}^m Z_g(v_i)
 -\mathbb E\prod_{i=1}^m Z_P(v_i)
 \right|
 \le \frac{\prod_{i=1}^m a_i}{g}\,
 e^{2mR}[C(m+1)(R+1)]^{C(m+1)}.
 \label{prob:centered-bound}
\end{equation}
The weights may repeat. Neither \(C\) nor the lower bound on \(g\)
depends on their sup norms. At orders zero and one the centered
moments agree exactly.
\end{theorem}

For uniformly bounded weights, the error in \eqref{prob:centered-bound} tends to zero if
\[
 mR+m\log((m+1)(R+1))=o(\log g).
\]
For fixed $m$ with $R=BL=o(\log g)$, the error is at most $g^{-1+o(1)}$. Section~\ref{sec:process} uses this estimate at each fixed order to prove finite-dimensional convergence. The scalar rate requires comparison up to an order $n$ that grows with $g$.

\begin{theorem}[Quantitative scalar central limit theorem]\label{thm:spectral}
Let $f$ and $B$ be as in Section~\ref{sec:conventions}, and fix $\tau>0$. There is a constant $C_{f,\tau,B}$ such that for every deterministic sequence $L=L(g)\to\infty$ with $L=o(\log g)$, the following estimate holds for all sufficiently large $g$.
\begin{equation}\label{eq:main-rate}
W_1\bigl(\mathcal L(\mathsf X_{g,L,\tau}),N(0,1)\bigr)
\le C_{f,\tau,B}
\left[\sqrt{\frac{L}{\log g}}+\frac1L\right].
\end{equation}
The constant is independent of the sequence $L(g)$, but the threshold for $g$ may depend on the sequence. In particular, the Wasserstein distance tends to zero.
\end{theorem}

The two terms in \eqref{eq:main-rate} balance at $L=(\log g)^{1/3}$, giving a bound of order $(\log g)^{-1/3}$. For $R=BL$, the order $n$ chosen in Lemma~\ref{lem:adaptive} then satisfies $nR\asymp_{f,B}\log g$. Although the sufficient condition after \eqref{prob:centered-bound} fails, \eqref{prob:probability-bound} and \eqref{sp:adaptive-error} show that the moment errors still tend to zero after summation against the polynomial coefficients.

In the $k=1$ term of \eqref{eq:kernel-definition} at length $x=Lu$, shifting the center by $b/L$ changes the phase by $bu$. The spectral process and the two auxiliary processes defined below, one from simple geodesics and one from the Poisson measure, have the same Gaussian limit.

\begin{theorem}[Local spectral process]\label{thm:process}
Fix $M,\tau_0>0$ and let $I=[-M,M]$. For $L\ge\max(2,2M/\tau_0)$ and $b\in I$, set
\[
\tau_b=\tau_0+b/L,\qquad \mathsf X_{g,L}(b)=\mathsf X_{g,L,\tau_b}.
\]
For every deterministic sequence $L=L(g)\to\infty$ with $L=o(\log g)$,
\begin{equation}\label{eq:main-process}
W_{1,\infty}\bigl(\mathcal L(\mathsf X_{g,L}),
\mathcal L(\mathsf G|_I)\bigr)\longrightarrow0,
\end{equation}
where $\mathsf G$ is a centered stationary Gaussian process with smooth sample paths and covariance
\begin{equation}\label{eq:main-covariance}
K_f(b,c)=\frac4{\sigma_f^2}\int_0^\infty uF(u)^2
\cos((b-c)u)\,du.
\end{equation}
We regard all processes as random elements of $C(I)$. We define the centered and normalized processes associated with simple geodesics and the Poisson measure, respectively, by
\[
\mathsf Y_{g,L}(b)=\sigma_f^{-1}Z_g(w_{L,\tau_b}),\qquad
\mathsf Z_L(b)=\sigma_f^{-1}Z_P(w_{L,\tau_b}),\qquad b\in I.
\]
For all $b\in I$, we use the same surface $X_g$ for $\mathsf X_{g,L}(b)$ and $\mathsf Y_{g,L}(b)$ and the same Poisson measure $\Pi$ from \eqref{eq:geometric-variables} for $\mathsf Z_L(b)$. The convergence in \eqref{eq:main-process} also holds for $\mathsf Y_{g,L}$ along the same sequences $L(g)$. For $\mathsf Z_L$ it holds as $L\to\infty$.
\end{theorem}

The limiting process $\mathsf G$ has standard normal marginals. Its correlation depends only on the separation $b-c$ in units of the window width and tends to zero as $|b-c|\to\infty$.

In the Poisson covariance, the cutoff error and the contribution of terms with $k\ge2$ are $o(1)$ uniformly on $I^2$ by Lemma~\ref{proc:covariance}. For $x=Lu$, the product of the two $k=1$ cosines gives phases $(b-c)u$ and $(2L\tau_0+b+c)u$. The integral of the second cosine against $uF(u)^2\,du$ tends to zero uniformly on $I^2$ by the Riemann--Lebesgue lemma, leaving \eqref{eq:main-covariance}.

A fixed frequency $\eta\ne\tau_0$ eventually lies outside $\tau_0+I/L$. For any finite set of distinct fixed positive frequencies $\omega_1,\ldots,\omega_d$, the separate argument following Proposition~\ref{prop:fdd} gives joint convergence of $(\mathsf X_{g,L,\omega_i})_{i=1}^d$ to $N_d(0,I_d)$ in $W_{1,2}$ under the same assumptions on $L$.

\paragraph{Scope of the spectral limits.}
The estimate $\mathbb E_g\|\mathsf X_{g,L}-\mathsf Y_{g,L}\|_\infty\to0$ in Lemma~\ref{proc:restoration} does not by itself imply convergence of spectral variances or covariances to the values given by $K_f$. We obtain no rate in \eqref{eq:main-process} and do not establish the optimality of \eqref{eq:main-rate}. The case $L\asymp\log g$ lies outside the range of both theorems.

\paragraph{Prime geodesics.}
Leung \cite[Theorem~1.1]{L26} proves a central limit theorem for the weighted count of prime geodesics and their iterates with $X<e^{k\ell_\gamma}\le X+H$ by letting $g\to\infty$ first and then $X\to\infty$. In the same order of limits, Rudnick \cite[Theorem~1.1]{R26} gives a mean-square estimate for $H=o(X)$. Corollary~\ref{cor:prime-geodesic} extends Leung's theorem to the simultaneous limit $g,X\to\infty$ with $\log X=o(\log g)$. The centering, normalization and conditions $1\le H\le X$ and $H/\log X\to\infty$ are unchanged.

Here $R=\log(X+H)=o(\log g)$. For each simple primitive geodesic, the total normalized weight of its iterates in the interval is at most $2R/\sqrt{2H\log X}=o(1)$. Theorem~\ref{thm:centered} therefore applies to this discontinuous weight at each fixed order.

\subsection{Relation to earlier work and proof organization}

\paragraph{Spectral statistics.}
For fixed $\tau>0$, the variance asymptotics of Rudnick \cite[Theorem~1.1]{R23} and the central limit theorem of Rudnick and Wigman \cite[Theorem~1.1]{RW23} imply convergence in $W_1$ along a suitably chosen sequence $L(g)\to\infty$ with $L(g)=o(\log g)$. Theorem~\ref{thm:spectral} gives a rate along \emph{every} deterministic sequence in the stated range.

For fixed $L\ge2$, the full geodesic sum in \eqref{sp:trace-identity} converges in law as $g\to\infty$ to $\int W_{L,\tau}\,d\Pi$ by \cite[Corollary~3.1]{RW23}. Its mean converges to $I_f(L,\tau)=\int W_{L,\tau}\,d\nu$ by \cite[Proposition~4.1]{R23}. Indeed, $W_{L,\tau}=2H_L$ in Rudnick's notation and $2\rho(x)=x\bigl(\frac{\sinh(x/2)}{x/2}\bigr)^2$. Lemma~\ref{lem:kernel} gives $W_{L,\tau}\in L^1(\nu)\cap L^2(\nu)$. Thus $\mathsf X_{g,L,\tau}$ converges in law to $\sigma_f^{-1}\int W_{L,\tau}\,(d\Pi-d\nu)$. To reduce to Fourier support in $[-1,1]$, one may replace $(f,L)$ by $(f(\cdot/c),cL)$ with $c=\max\{1,B\}$, leaving the statistic, weight and normalization unchanged.

As $L\to\infty$, the limiting law approaches $N(0,1)$ in bounded Lipschitz distance by \cite[proof of Theorem~3.2]{RW23}. Rudnick's variance asymptotics give $\lim_{L\to\infty}\lim_{g\to\infty}\mathbb E_g[\mathsf X_{g,L,\tau}^2]=1$. Choose $L_j\to\infty$ so that both errors are at most $1/(2j)$. Then choose strictly increasing genera $g_j$ with $\log g_j\ge jL_j$ so that for all $g\ge g_j$ the law at $L_j$ and its second moment are within $1/(2j)$ of their respective limits. Setting $L(g)=L_j$ for $g_j\le g<g_{j+1}$ gives $L(g)=o(\log g)$ and weak convergence. Bounded second moments imply uniform integrability of the absolute values, hence convergence in $W_1$.

A related Gaussian process arises on a fixed surface. Moy \cite[Theorems~1.7--1.8]{Moy26b} obtains Gaussian field limits in $C^\infty_{\rm loc}$ for randomly perturbed semiclassical Schr\"odinger operators near an Anosov energy level. In one limit he samples the energy shift uniformly with a typical perturbation held fixed. In the other he samples the perturbation. In the Gaussian orthogonal ensemble (GOE) case, the covariance of the limiting field has the form \eqref{eq:main-covariance} after variance normalization. In Theorem~\ref{thm:process} the randomness comes from the surface.

Rudnick and Wigman \cite{RW25} take the variance of the fluctuating term over the spectral parameter at scale $T$ on each surface. As $g\to\infty$ and then $L,T\to\infty$ with $L=o(\log T)$, this variance converges in probability under Weil--Petersson measure to the GOE value. Hide, Macera and Thomas \cite[Theorem~1.4]{HMT25} obtain a genus expansion for $g^{-1}\mathbb E_g\operatorname{Tr}(A^t)$, taking the power of a fixed spectral multiplier $A$ before the trace and allowing $t$ to grow with $g$. For random covers, Maoz \cite{Mao26} and Moy \cite[Theorem~1.7]{Moy26} take the covering degree to infinity before shrinking the window. In Moy's theorem the central frequency also tends to infinity.

\paragraph{Estimates for geodesic tuples.}
The main difficulty is to control tuples containing an intersecting pair as both the tuple size $r$ and the individual length cutoff $R$ grow. For a tuple of distinct simple closed geodesics, let $S_j$ be the filled support of the curves in the $j$th connected component of the intersection graph. We obtain $S_j$ by adjoining the complementary disks to a small regular neighborhood of the union of these curves. The total support complexity $K=\sum_j|\chi(S_j)|$ in \eqref{int:complexity-definition} is positive exactly when some pair intersects. An isolated curve has annular support and contributes zero.

Mirzakhani and Petri \cite[proof of Proposition~4.5, p.~16]{MP19} treat fixed length windows. The number of components of the separating multicurve in their proof may grow with the cutoff, and the dependence on this number is implicit. Proposition~\ref{prop:intersecting} makes the dependence on $r$ and $R$ explicit. For pairs, the estimate of Wu and Xue \cite[Theorem~58]{WX25} at total length cutoff $2R$ is sharper when $R\to\infty$ and $R=O(\log g)$.

Anantharaman and Monk \cite[Section~5.5]{AMI} develop integration formulas for ordered multiloops, including disconnected local types. For Poisson and cluster limits on surfaces with cusps, see \cite{BL26,GT26,LiW26}. Related cutting arguments in \cite[Lemma~4.6]{GT26} and \cite[Lemma~I.3]{LiW26} use a fixed tuple size and length cutoff. Wang et al.~\cite[Appendix~K.2]{LiW26} allow a growing boundary length cutoff for a fixed number of disjoint pairs of pants with two cusps each.

For a restricted family of figure-eight geodesics, Huang \cite[Theorems~3.6 and 6.8]{Huang26} estimates mixed moments of fixed order for disjoint supporting subsurfaces and bounds the error from discarding curves whose closed supports meet those of other curves in the family.

Hide, Macera and Thomas \cite[Lemmas~2.3, 2.12--2.13 and proof of Proposition~2.10]{HMT25} bound the complexity of a surface linearly in the length of a filling geodesic. Their volume estimates track the complexity and the order of expansion under polynomial lower bounds on the genus. Nie, Wu and Xue \cite[Proposition~25]{NWX23} treat complementary volumes at fixed positive complexity. For one connected subsurface of complexity $K$ with no additional curves, Huang \cite[Theorem~2.2 and Lemma~4.6]{HuangGap26} gives estimates of the form \eqref{int:zero-coefficient} for $g\ge CK^2$.

\paragraph{Proof organization.}
Section~\ref{dis:section} uses monotonicity estimates for volume coefficients and volumes \cite{LW21,M13} to treat disjoint tuples. Those with connected complement give the Poisson main term. We bound the contribution of those with disconnected complement separately.

Section~\ref{int:section} treats tuples containing an intersecting pair. For such a tuple of $r$ curves of lengths at most $R$, Lemma~\ref{int:area-complexity} gives $1\le K\le rR/\pi$. Using volume estimates from \cite{HMT25,NWX23}, we obtain the factor $g^{-K}$ in the normalized volume sum \eqref{int:zero-coefficient} at zero boundary lengths for several subsurfaces and additional disjoint curves when $g\ge2K+8$. The remaining factor is explicit in $K$ and $r$. Under the genus hypothesis of Proposition~\ref{prop:intersecting}, the bounds in Lemma~\ref{int:exact-complexity} are dominated by a geometric series in $K$. Combining the three cases proves Theorem~\ref{thm:factorial}.

Section~\ref{sec:probability} deduces Theorem~\ref{thm:centered} and applies it to prime geodesics. Jackson approximation then gives a Wasserstein bound for the centered, truncated sum over simple geodesics and its Poisson counterpart. Section~\ref{sp:section} uses the trace formula to separate the cutoff error for short simple geodesics and the contribution of non-simple geodesics. Combining estimates for these two terms with the Wasserstein bound and a normal approximation for the Poisson integral proves Theorem~\ref{thm:spectral}.

In Section~\ref{sec:process}, Proposition~\ref{prop:fdd} gives convergence on each fixed grid. Derivative estimates control the interpolation error for the auxiliary processes, and Lemma~\ref{proc:restoration} transfers convergence to the spectral process, proving Theorem~\ref{thm:process}.


\section{Disjoint tuples and Weil--Petersson volumes}
\label{dis:section}

Cutting along \(r\) pairwise disjoint simple closed geodesics produces
\(2r\) boundary circles. If the cut surface is connected, it has genus
\(g-r\). Otherwise we must sum over the ways to distribute the circles
among the components and over their possible genera. We need volume
estimates uniform in the number of components and in the number of
boundary circles on each.
The estimates for individual geodesics will control the centering and
the error terms in Sections~\ref{sec:probability}--\ref{sec:process}.

\subsection{Volume conventions and uniform estimates}

Following Anantharaman and Monk \cite[\S2.3.4 and Remark~2.7]{AMI},
let \(V_{h,n}(\boldsymbol\ell)\) denote the Weil--Petersson volume
of the moduli space of surfaces of genus \(h\) with \(n\) labelled
boundary components of lengths \(\ell_1,\ldots,\ell_n\).
A zero length denotes a cusp.
For the once-holed torus we use
\[
 V_{1,1}(x)=\tfrac12
 \operatorname{Vol}_{1,1,x}^{\mathrm{WP}}(\mathcal M_{1,1}(x)).
\]
Write \(V_{h,n}=V_{h,n}(\mathbf0)\) and \(V_g=V_{g,0}\).
The exact cutting formulas below assume \(g\ge3\).
The proof of Lemma~\ref{lem:short-intensity} also covers genus two.

Set \(s(x)=\sinh(x/2)/(x/2)\) for \(x>0\) and \(s(0)=1\).
The density in \eqref{eq:geometric-variables} satisfies
\begin{equation}\label{dis:shc}
 \rho(x)=\frac{x}{2}s(x)^2,\qquad x>0.
\end{equation}
In the upper bound \eqref{dis:boundary-upper}, each cut curve of length
\(x\) contributes two factors \(s(x)\), one for each side. Together
with \(x/2\) from the cutting formula, they give \(\rho(x)\).

Let \((h,n)\) be a stable signature, so \(2h-2+n>0\).
Write \(d=|\mathbf d|=\sum_i d_i\) for the total degree in the squared
boundary lengths. Define the normalized coefficients
\(a_{h,n}(\mathbf d)\) by
\begin{equation}\label{dis:volume-polynomial}
 \frac{V_{h,n}(\boldsymbol\ell)}{V_{h,n}}
 =
 \sum_{\mathbf d\in\mathbb Z_{\ge0}^{\,n}}
 a_{h,n}(\mathbf d)
 \prod_{i=1}^n\frac{(\ell_i/2)^{2d_i}}{(2d_i+1)!}.
\end{equation}
For \(n\ge1\) and \(d\le3h+n-3\), the coefficients are the intersection
numbers in \cite[(4.1) and Theorem~4.4]{HMT25} divided by the
constant coefficient of the volume polynomial in the same convention.
Set \(a_{h,n}(\mathbf d)=0\) for \(d>3h+n-3\).
The expansion extends to zero boundary lengths by continuity.
For \(n=0\) we take \(a_{h,0}(\varnothing)=1\) and the empty
product to be one. The coefficients are nonnegative
\cite[Theorem~18(1)]{NWX23} and nonincreasing in each index
\cite[Lemma~A.2 and Corollary~A.3]{LW21}. By normalization at zero,
\begin{equation}\label{dis:coefficient-positive}
 0\le a_{h,n}(\mathbf d)\le1,\qquad a_{h,n}(\mathbf0)=1
\end{equation}
for every stable signature.
The factor \(1/2\) in \(V_{1,1}\) cancels upon normalization.
Replacing the coefficients in \eqref{dis:volume-polynomial} by one
and using \(s(x)=\sum_{j\ge0}(x/2)^{2j}/(2j+1)!\) gives
\begin{equation}\label{dis:boundary-upper}
 0\le V_{h,n}(\boldsymbol\ell)
 \le V_{h,n}\prod_{i=1}^n s(\ell_i).
\end{equation}

There is a universal \(D>1\) such that, whenever \(h>D(n+1)\),
\begin{align}
 |a_{h,n}(\mathbf d)-1|
 &\le \frac{D(n+1)}{h}
       \left(1+d+\frac{d^2}{2}\right),
       \label{dis:coefficient-error}\\
 \left|\frac{V_{h-1,n+2}}{V_{h,n}}-1\right|
 &\le \frac{D(n+1)}{h}.
       \label{dis:adjacent-volume}
\end{align}
Taking \(k=0\) in \(A1(k)\) and \(A4(k)\) of
\cite[Theorem~4.2 and Proposition~4.17]{HMT25} gives
\eqref{dis:coefficient-error} and \eqref{dis:adjacent-volume}, respectively.
If \(c\) is the constant there, we may take \(D\ge c^c\).
For \eqref{dis:coefficient-error}, the multinomial theorem gives
\(\sum_{|\mathbf t|\le2}\mathbf d^{\mathbf t}/\mathbf t!
=1+d+d^2/2\).
For \(d>3h+n-3\), the coefficient vanishes and \(d\ge h\), so
the right-hand side of \eqref{dis:coefficient-error} is at least one.

For \(u\ge1\) and \(n\ge0\), \cite[Lemma~3.2(3)]{M13} gives
\begin{equation}\label{dis:monotonicity}
 V_{u,n+2}\ge V_{u-1,n+4}.
\end{equation}

Once the boundary circles have been assigned to the components, we sum
over the possible genera with total negative Euler characteristic \(N\)
fixed. There are universal constants \(c_0>0\) and \(D_0\ge1\) such
that, for \(q\ge1\), \(n_1,\ldots,n_q\ge0\) and \(N\ge2\),
\begin{equation}\label{dis:convolution}
 \sum_{\substack{h_1,\ldots,h_q\ge0\\
             2h_j-2+n_j\ge1\ (1\le j\le q)\\
             \sum_j(2h_j-2+n_j)=N}}
 \prod_{j=1}^q V_{h_j,n_j}
 \le c_0\left(\frac{D_0}{N}\right)^{q-1}\mathcal V_N,
 \qquad
 \mathcal V_N=
 \begin{cases}
 V_{N/2+1,0},&N\text{ even},\\
 V_{(N+1)/2,1},&N\text{ odd}.
 \end{cases}
\end{equation}
This estimate is due to Nie, Wu and Xue \cite[Lemma~24]{NWX23},
who use our normalization of \(V_{1,1}\). Each component beyond the
first contributes a factor \(D_0/N\) to the bound, uniformly in the
boundary counts. See also \cite[Lemma~2.8]{HMT25}.

\subsection{Connected complements}

We write \(\mathbb R_+=(0,\infty)\) and evaluate all density ratios
in this section at positive lengths.

We use the same counting convention for connected and disconnected
complements. Temporarily orient the \(r\) curves of an ordered tuple
and label the left and right sides of curve \(i\) by \((i,+)\) and
\((i,-)\), respectively. On a fixed surface each ordered tuple of
distinct unoriented curves admits \(2^r\) choices of orientations,
all with the same lengths. For length statistics we therefore sum
over the corresponding mapping class group orbits of oriented tuples
and divide by \(2^r\). The order is fixed, so there is no factor \(1/r!\).

Let \(\mathcal C_r(X)\) consist of the ordered \(r\)-tuples of distinct,
pairwise disjoint elements of \(\mathcal C_{\mathrm{simp}}(X)\) whose union has
connected complement. This family is empty for \(r>g\).
For \(1\le r\le g\) and \(g\ge3\), cutting gives a surface of signature
\((g-r,2r)\), with two copies of each length \(x_i\).
By the classification of surfaces with labelled boundary components,
the ordered tuples with orientations assigned to the curves form
one mapping class group orbit. For a bounded nonnegative Borel function
\(\Phi\) of compact support, \cite[Theorem~2.5]{AMI} and the preceding
convention give
\begin{equation}\label{dis:connected-cutting}
 \mathbb E_g\sum_{\boldsymbol\gamma\in\mathcal C_r(X_g)}
 \Phi(\ell_{\gamma_1},\ldots,\ell_{\gamma_r})
 =
 \frac{1}{2^rV_g}
 \int_{\mathbb R_+^r}\Phi(\mathbf x)
 V_{g-r,2r}(x_1,x_1,\ldots,x_r,x_r)
 \prod_{i=1}^r x_i\,d\mathbf x .
\end{equation}
The coefficient agrees with \cite[Theorem~2.2]{MP19}.
Monotone convergence extends \eqref{dis:connected-cutting} to all
nonnegative Borel \(\Phi\), and hence to signed Borel \(\Phi\) by
decomposition into positive and negative parts whenever the integral
with \(|\Phi|\) is finite. Write \(H_{g,r}^{\mathrm C}\) for the continuous
density of the expected counting measure in \eqref{dis:connected-cutting}.

For bounded measurable weights \(v_i\) supported in \((0,R]\), and
positive integers \(p_i\), set
\begin{equation}\label{dis:masses}
 \mu_i=\int_0^\infty v_i(x)^{p_i}\rho(x)\,dx,\qquad
 J_i=\int_0^\infty |v_i(x)|^{p_i}\rho(x)\,dx,\qquad
 P=\prod_{i=1}^r\|v_i\|_\infty^{p_i}.
\end{equation}

\begin{proposition}[Tuples with connected complement]
\label{prop:connected}
There is a universal \(C>1\) such that, for \(R>0\), \(r\ge1\),
\(g\ge C(r+1)\) and all weights and powers as in \eqref{dis:masses},
\begin{equation}\label{dis:connected-weighted}
 \left|
 \mathbb E_g\sum_{\boldsymbol\gamma\in\mathcal C_r(X_g)}
 \prod_{i=1}^r v_i(\ell_{\gamma_i})^{p_i}
 -\prod_{i=1}^r\mu_i
 \right|
 \le
 \frac{C(r+1)^3(1+R)^2}{g}\prod_{i=1}^r J_i
 \le
 \frac{C(r+1)^3(1+R)^2}{g}P e^{rR}.
\end{equation}
For \(r\ge1\) and \(g-r>D(2r+1)\), the following pointwise bounds
hold on \(\mathbb R_+^r\), where \(s_\Sigma=\sum_i x_i\).
\begin{align}
 \left|\frac{H_{g,r}^{\mathrm C}(\mathbf x)}
                  {\prod_i\rho(x_i)}-1\right|
 &\le
 \frac{Dr^2}{g-r+1}
 +\frac{5D(2r+1)s_\Sigma^2}{8(g-r)}, \label{dis:connected-density}\\
 0\le H_{g,r}^{\mathrm C}(\mathbf x)
 &\le (1+D/g)\prod_i\rho(x_i). \label{dis:connected-upper}
\end{align}
\end{proposition}

\begin{proof}
Assume that \(g-r>D(2r+1)\). We first prove the pointwise bounds
\eqref{dis:connected-density} and \eqref{dis:connected-upper}.
We then integrate \eqref{dis:connected-density} to obtain
\eqref{dis:connected-weighted}. By \eqref{dis:shc} and
\eqref{dis:connected-cutting},
\[
 \frac{H_{g,r}^{\mathrm C}(\mathbf x)}{\prod_i\rho(x_i)}
 =\underbrace{\frac{V_{g-r,2r}}{V_g}}_{T_{g,r}}\,
  \underbrace{\frac{V_{g-r,2r}(x_1,x_1,\ldots,x_r,x_r)}
                   {V_{g-r,2r}\prod_i s(x_i)^2}}_{b_{g,r}(\mathbf x)}.
\]
The first factor is the volume ratio at zero boundary lengths.
The second compares the volume at the paired lengths with the upper
bound in \eqref{dis:boundary-upper}.

To estimate \(T_{g,r}\), write
\[
 T_{g,r}=\prod_{j=0}^{r-1}q_j,\qquad
 q_j=\frac{V_{g-j-1,2j+2}}{V_{g-j,2j}}\quad(0\le j<r).
\]
For each \(j\) in this range, \eqref{dis:adjacent-volume} gives
\[
 |q_j-1|\le\frac{D(2j+1)}{g-j}.
\]
For \(1\le j<r\), \eqref{dis:monotonicity} with \(u=g-j\) and
\(n=2j-2\) gives \(q_j\le1\). For \(j=0\) we use only
\eqref{dis:adjacent-volume}.
Thus, with \(B_r=\prod_{j=1}^{r-1}q_j\), including the empty product,
\[
 0\le1-B_r\le\sum_{j=1}^{r-1}(1-q_j),\qquad
 T_{g,r}-1=(q_0-1)B_r+(B_r-1).
\]
Consequently,
\begin{equation}\label{dis:cusp-ratio}
 |T_{g,r}-1|
 \le D\sum_{j=0}^{r-1}\frac{2j+1}{g-j}
 \le\frac{Dr^2}{g-r+1},
 \qquad
 0<T_{g,r}\le1+D/g.
\end{equation}
The initial ratio can exceed one. Indeed, \cite[Theorem~2.5]{MP19}
with \(n=0\) gives \(q_0=1+3/(\pi^2g)+O(g^{-2})\).

To estimate \(b_{g,r}\), consider a surface of genus \(h>D(n+1)\)
with arbitrary nonnegative boundary lengths \(\boldsymbol\ell\).
For \(z>0\), let \(N_z\) have the distribution obtained by
normalizing the series for \(s(2z)\), so that
\[
 \mathbb P(N_z=d)=\frac{z^{2d}}{(2d+1)!\,s(2z)}
 \qquad(d=0,1,\ldots).
\]
Set \(N_0=0\). Let \(D_1,\ldots,D_n\) be independent, with \(D_i\)
distributed as \(N_{\ell_i/2}\), and put \(N=\sum_i D_i\).
By independence and \eqref{dis:volume-polynomial}, with the coefficients
extended by zero,
\[
 \frac{V_{h,n}(\boldsymbol\ell)}
      {V_{h,n}\prod_i s(\ell_i)}
 =\mathbb E\bigl[a_{h,n}(D_1,\ldots,D_n)\bigr].
\]
The term with \(N=0\) contributes no error since \(a_{h,n}(\mathbf0)=1\).
For \(d\ge1\), \(1+d+d^2/2\le(5/2)d^2\). Thus
\eqref{dis:coefficient-error} bounds the absolute difference between this
expectation and one by
\(\frac{5D(n+1)}{2h}\mathbb E N^2\).

Since \(d^2/(2d+1)!\le 1/[4(2d-1)!]\) for \(d\ge1\),
\begin{equation}\label{dis:generating-moments}
 \mathbb E N_z^2
 \le \frac{z^2}{4s(2z)}\sum_{d\ge1}\frac{z^{2d-2}}{(2d-1)!}
 =\frac{z^2}{4}.
\end{equation}
The triangle inequality gives
\(\|N\|_2\le\sum_i\|D_i\|_2\le\frac14\sum_i\ell_i\).
Together with \eqref{dis:coefficient-positive}, this yields
\begin{equation}\label{dis:boundary-defect}
 0\le
 1-\frac{V_{h,n}(\boldsymbol\ell)}
          {V_{h,n}\prod_i s(\ell_i)}
 \le \frac{5D(n+1)}{32h}
       \left(\sum_i\ell_i\right)^2 .
\end{equation}
For \(h=g-r\), \(n=2r\) and the paired lengths, the total boundary
length is \(2s_\Sigma\). Hence \eqref{dis:boundary-defect} gives
\[
 0\le1-b_{g,r}(\mathbf x)
 \le\frac{5D(2r+1)s_\Sigma^2}{8(g-r)}.
\]
Since \(0\le b_{g,r}\le1\), the bounds \eqref{dis:connected-density}
and \eqref{dis:connected-upper} now follow from \eqref{dis:cusp-ratio}
and the identity
\[
 T_{g,r}b_{g,r}-1
 =(T_{g,r}-1)b_{g,r}+(b_{g,r}-1).
\]
By \eqref{dis:connected-cutting} and \eqref{dis:masses}, the difference
in \eqref{dis:connected-weighted} is the integral of
\(\prod_i v_i(x_i)^{p_i}\) against the density difference
\(H_{g,r}^{\mathrm C}(\mathbf x)-\prod_i\rho(x_i)\).
Take absolute values and apply \eqref{dis:connected-density}
with \(s_\Sigma\le rR\) on the support.
If \(C\) is large enough, \(g\ge C(r+1)\) ensures all the preceding
hypotheses and \(g-r\ge g/2\).  This proves the first inequality in
\eqref{dis:connected-weighted}.
Finally,
\begin{equation}\label{dis:intensity-mass}
 \nu((0,R])=\int_0^R\rho(x)\,dx
 \le\int_0^R\sinh x\,dx=\cosh R-1\le e^R,
\end{equation}
because \(\rho(x)=x^{-1}\int_0^x\sinh t\,dt\le\sinh x\).
Thus \(\prod_iJ_i\le P e^{rR}\), proving the second inequality.
\end{proof}

\subsection{Disconnected complements}

Let \(\mathcal S_r(X)\) consist of the ordered \(r\)-tuples of distinct,
pairwise disjoint elements of \(\mathcal C_{\mathrm{simp}}(X)\) whose union has
disconnected complement. The individual curves need not separate
\(X\). For a fixed distribution of the boundary circles among \(c\ge2\)
components, \eqref{dis:convolution} gives a factor \(D_0/(2g-2)\) for
each component after the first. We must therefore count the possible
distributions.

With the orientations fixed as above, partition the set of side labels
\[
 H_r=\{(i,+),(i,-):1\le i\le r\}
\]
according to the components of the cut surface. For each block \(B\)
of the resulting partition \(\mathcal P\), the corresponding component
has genus \(h_B\) and \(n_B=|B|\) boundary components.
The dual graph \(G_{\mathcal P}\) has the blocks as vertices.
The two labels \((i,+)\) and \((i,-)\) represent the half-edges of
edge \(i\), which joins the blocks containing these labels.
Loops and multiple edges are allowed. Gluing recovers \(X\), so
the graph is connected. The admissible data satisfy
\begin{equation}\label{dis:stable-data}
 \begin{gathered}
 G_{\mathcal P}\text{ connected},\qquad c=|\mathcal P|\ge2,\qquad
 2h_B-2+n_B\ge1,\\
 \sum_B n_B=2r,\qquad
 \sum_B h_B=g-r+c-1.
 \end{gathered}
\end{equation}
Since the graph is connected and has \(r\) edges, \(2\le c\le r+1\).
The genus identity follows from
additivity of Euler characteristic,
\(\sum_B(2h_B-2+n_B)=2g-2\).

These data classify the mapping class group orbits of ordered tuples
in \(\mathcal S_r(X)\) with an orientation assigned to each curve.
Indeed, for each \(i\), glue the boundary circles labelled \((i,+)\)
and \((i,-)\) by an orientation-reversing homeomorphism. This gives
a connected closed surface of genus \(g\). An innermost inessential
curve would cut off a disk, and two consecutive parallel curves would
bound an annular component. Stability excludes both.
Conversely, cutting along disjoint, nonparallel essential simple
closed curves gives only stable components.
The classification of oriented surfaces with
labelled boundaries supplies homeomorphisms between any two realizations
of the data. Adjusting these homeomorphisms in boundary collars
makes them compatible with the gluing maps.
Each vertex is determined by its nonempty set of half-edge labels, even
when signatures repeat. Thus graph automorphisms and permutations of
components introduce no further symmetry factor.

Let \(\mathbf x_B\) contain \(x_i\) once for each half-edge
\((i,\pm)\in B\), hence twice if edge \(i\) is a loop at \(B\).
For \(g\ge3\), we apply \cite[Theorem~2.5]{AMI} to each oriented
orbit and divide the sum by~\(2^r\).
As~in~\eqref{dis:connected-cutting}, monotone convergence extends
the formula to all nonnegative Borel functions \(\Phi\).
\begin{equation}\label{dis:disconnected-cutting}
 \begin{split}
 &\mathbb E_g\sum_{\boldsymbol\gamma\in\mathcal S_r(X_g)}
             \Phi(\ell_{\gamma_1},\ldots,\ell_{\gamma_r})\\
 &\quad=\frac1{2^rV_g}\int_{\mathbb R_+^r}
 \Phi(\mathbf x)\prod_i x_i
 \sum_{\substack{\mathcal P\vdash H_r\\
             G_{\mathcal P}\ {\rm connected},\ |\mathcal P|\ge2}}
 \ \sum_{\substack{h_B\ge0,\ 2h_B-2+|B|\ge1\\
               \sum_B h_B=g-r+|\mathcal P|-1}}
 \prod_{B\in\mathcal P}V_{h_B,|B|}(\mathbf x_B)\,d\mathbf x .
 \end{split}
\end{equation}
Denote the continuous density of the expected counting measure in
\eqref{dis:disconnected-cutting} by \(H_{g,r}^{\mathrm S}\).

\begin{proposition}[Tuples with disconnected complement]
\label{prop:disconnected}
There is a universal \(C>1\) such that, for all \(g\ge3\),
\(r\ge1\), \(R>0\), and all weights and powers as in
\eqref{dis:masses},
\begin{equation}\label{dis:disconnected-weighted}
 \mathbb E_g\sum_{\boldsymbol\gamma\in\mathcal S_r(X_g)}
       \prod_i|v_i(\ell_{\gamma_i})|^{p_i}
 \le\frac{C(2r)^{2r}}{g}\prod_i J_i
 \le\frac{C(2r)^{2r}}{g}P e^{rR}.
\end{equation}
\end{proposition}

\begin{proof}
Order the blocks by their least label in a fixed ordering of \(H_r\).
By \eqref{dis:stable-data} we may apply \eqref{dis:convolution}
with \(q=c\) and \(N=2g-2\).
Since \(\mathcal V_{2g-2}=V_g\), we obtain
\begin{equation}\label{dis:partition-genus-sum}
 \frac1{V_g}
 \sum_{\substack{h_B\ge0,\ 2h_B-2+n_B\ge1\\
                \sum_B h_B=g-r+c-1}}
 \prod_BV_{h_B,n_B}
 \le c_0\left(\frac{D_0}{2g-2}\right)^{c-1}.
\end{equation}
Each \(x_i\) occurs twice, so \eqref{dis:boundary-upper} bounds the
product of volumes by \(\bigl(\prod_B V_{h_B,n_B}\bigr)\prod_i s(x_i)^2\).
Using \eqref{dis:shc} in \eqref{dis:disconnected-cutting}, we obtain
\begin{equation}\label{dis:component-sum}
 0\le
 \frac{H_{g,r}^{\mathrm S}(\mathbf x)}{\prod_i\rho(x_i)}
 \le
 c_0\sum_{\substack{\mathcal P\vdash H_r\\
         G_{\mathcal P}\ {\rm connected},\ |\mathcal P|\ge2}}
 \left(\frac{D_0}{2g-2}\right)^{|\mathcal P|-1}.
\end{equation}

Dropping the connectedness condition in \eqref{dis:component-sum},
we sum over all partitions of \(H_r\) into at least two blocks.
For \(2\le c\le2r\) there are at most \(c^{2r}/c!\) partitions into
\(c\) blocks, since
labelling the blocks of each partition gives \(c!\) distinct surjections
from \(H_r\) onto \(\{1,\ldots,c\}\).
Using \(c^{2r}\le(2r)^{2r}\), \((2g-2)^{1-c}\le(2g-2)^{-1}\)
and \(D_0\ge1\), we obtain
\[
 \frac{H_{g,r}^{\mathrm S}(\mathbf x)}{\prod_i\rho(x_i)}
 \le \frac{c_0(2r)^{2r}}{2g-2}\sum_{c=2}^{2r}\frac{D_0^{c-1}}{c!}
 \le \frac{c_0 e^{D_0}(2r)^{2r}}{2g-2}.
\]
Integration and \eqref{dis:intensity-mass} prove
\eqref{dis:disconnected-weighted}.
\end{proof}

For \(r=1\), the partition consists of two singleton blocks.  The sum on
the left of \eqref{dis:disconnected-cutting} is then over simple separating
geodesics, and the formula becomes
\begin{equation}\label{dis:separating-one}
 \mathbb E_g\sum_{\gamma\ {\rm simple\ separating}}\Phi(\ell_\gamma)
 =
 \frac1{2V_g}\int_0^\infty \Phi(x)x
       \sum_{h=1}^{g-1}V_{h,1}(x)V_{g-h,1}(x)\,dx .
\end{equation}
For \(h<g/2\), the terms indexed by \(h\) and \(g-h\) are equal,
so pairing them cancels the factor \(1/2\). If \(g\) is even,
the term \(h=g/2\) retains that factor.
The once-holed-torus factor is already included in the definition of
\(V_{1,1}\).  Equivalently, \eqref{dis:separating-one} follows by halving the
contribution of oriented separating geodesics in \cite[Example~2.6]{AMI}.

\subsection{The one-point density and short curves}

For large \(g\) we compare the expected counting measure of simple
geodesic lengths with \(\nu\) to control the difference between the
means used for centering in Section~\ref{sec:probability}.
We also need a bound near zero to prove integrability in the trace
formula for every \(g\ge2\) and to estimate the cutoff error.

\begin{corollary}[Uniform one-point comparison]\label{prop:onepoint}
There are universal constants \(C>0\) and \(g_0\ge3\) such that, for
every \(g\ge g_0\), the expected counting measure of the lengths of
primitive simple closed geodesics counted without orientation has a
density \(H_g^{\mathrm{simp}}\) satisfying, for every \(x>0\),
\begin{equation}\label{dis:onepoint-density}
 0\le H_g^{\mathrm{simp}}(x)\le(1+C/g)\rho(x)\le2\rho(x),
 \qquad
 |H_g^{\mathrm{simp}}(x)-\rho(x)|
 \le\frac{C(1+x)^2}{g}\rho(x).
\end{equation}
Consequently, for a bounded measurable \(v\) supported in \((0,R]\)
and any positive integer \(p\),
\begin{equation}\label{dis:onepoint-test}
 \left|\mathbb E_g\sum_{\gamma\ {\rm simple}}v(\ell_\gamma)^p
             -\int_0^\infty v(x)^p\rho(x)\,dx\right|
 \le\frac{C(1+R)^2}{g}
             \int_0^\infty |v(x)|^p\rho(x)\,dx .
\end{equation}
In the notation of \eqref{eq:geometric-variables},
\begin{equation}\label{dis:bounded-mean}
 |\mathbb E_gY_g(v)|\le2\|v\|_\infty e^R,\qquad
 \left|\mathbb E_gY_g(v)-\int v\,d\nu\right|
 \le\frac{C(1+R)^2}{g}\|v\|_\infty e^R.
\end{equation}
\end{corollary}

\begin{proof}
For \(r=1\), the nonseparating and separating densities are
\(H_{g,1}^{\mathrm C}\) and \(H_{g,1}^{\mathrm S}\), respectively.
Their sum is \(H_g^{\mathrm{simp}}\).  For \(g-1>3D\), the first density satisfies
\eqref{dis:connected-density} and \eqref{dis:connected-upper}
at every \(x>0\). For the separating contribution,
\eqref{dis:component-sum} with \(r=1\) gives
\[
 0\le H_{g,1}^{\mathrm S}(x)
 \le\frac{c_0D_0}{2g-2}\rho(x)\qquad(g\ge3).
\]
Adding this estimate to \eqref{dis:connected-upper} and taking \(g_0\)
large enough gives the upper bound in \eqref{dis:onepoint-density}.
For the absolute error, use \eqref{dis:connected-density} at \(r=1\)
and the inequality
\[
 |H_g^{\mathrm{simp}}(x)-\rho(x)|
 \le |H_{g,1}^{\mathrm C}(x)-\rho(x)|+H_{g,1}^{\mathrm S}(x).
\]
Integrating the density difference against \(v^p\) and using
\eqref{dis:onepoint-density} gives \eqref{dis:onepoint-test}.
For \(p=1\), this estimate, the upper bound in \eqref{dis:onepoint-density}
and \eqref{dis:intensity-mass} give \eqref{dis:bounded-mean}.
\end{proof}

\begin{lemma}[Short-curve intensity in every genus]
\label{lem:short-intensity}
There is a universal \(C_s<\infty\) such that, for every nonnegative
Borel \(h\) supported in \((0,1]\),
\begin{equation}\label{dis:short-intensity}
 \sup_{g\ge2}
 \mathbb E_g\sum_{\gamma\ {\rm simple}}h(\ell_\gamma)
 \le C_s\int_0^1h(x)x\,dx.
\end{equation}
The integral and expectation may both be infinite.
\end{lemma}

\begin{proof}
First suppose that \(h\) is bounded and supported away from zero.
For all sufficiently large genera,
\eqref{dis:onepoint-density} and \(\rho(x)\le Cx\) on \((0,1]\)
give the assertion.  For each of the finitely many remaining genera,
including \(g=2\), the cutting formula \cite[Theorem~2.2]{MP19}
expresses the simple-geodesic length density as \(x/V_g\) times
a positive linear combination of
\[
 V_{g-1,2}(x,x)
 \quad\text{and}\quad
 V_{j,1}(x)V_{g-j,1}(x),\qquad 1\le j\le g-1.
\]
The coefficients depend only on the curve type and absorb the
genus-two symmetry factor \cite[Remark~2.7]{AMI}.
The displayed volume polynomials are bounded on \([0,1]\).  Taking the
maximum of the resulting bounds and the large-genus bound gives a
single constant \(C_s\) for all \(g\ge2\).
For general \(h\), apply the bound to
\(\min\{h,N\}\mathbf1_{[1/N,1]}\) and let \(N\to\infty\).
Monotone convergence for each \(g\) gives \eqref{dis:short-intensity}.
\end{proof}

\subsection{Non-simple geodesics}

Let \(\mu_g^{\rm ns}\) be the expected counting measure of the lengths
of primitive closed geodesics with self-intersections, counted without
orientation.
The deterministic bound for all primitive geodesics in
\cite[Lemma~2.2]{AMI} gives \(\mu_g^{\rm ns}((0,T])<\infty\)
for every \(T>0\).

In the proof of Corollary~\ref{cor:prime-geodesic} we need the expected
count at a single length cutoff. In \eqref{sp:stieltjes} we integrate
this count over a range of cutoffs, so we need a bound uniform in \(T\).

\begin{lemma}[Expected number of non-simple geodesics up to length \(T\)]\label{sp:nonsimple-count}
For every \(K,\epsilon>0\), there are \(C_{K,\epsilon}<\infty\) and
\(g_0(K,\epsilon)\ge3\) such that, for all \(g\ge g_0(K,\epsilon)\),
\begin{equation}\label{sp:nonsimple-cumulative}
 N_g^{\rm ns}(T):=\mu_g^{\rm ns}((0,T])
       \le\frac{C_{K,\epsilon}}g e^{(1+\epsilon)T}
       \qquad(0\le T\le K\log g).
\end{equation}
\end{lemma}

\begin{proof}
Fix \(K,\epsilon>0\) and put \(U_g(T)=g e^{-(1+\epsilon)T}N_g^{\rm ns}(T)\).
By Wu and Xue \cite[Theorem~58]{WX25}, \(U_g(T(g))\) remains bounded
along every sequence \(T(g)\to\infty\) with \(T(g)\le K\log g\).
There exist \(T_0,g_0,C\) such that \(U_g(T)\le C\) for
\(g\ge g_0\) and \(T_0\le T\le K\log g\).
Otherwise we could choose strictly increasing genera \(g_j\) and
\(j\le T_j\le K\log g_j\) with \(U_{g_j}(T_j)>j\).
Setting \(T(g_j)=T_j\) and \(T(g)=K\log g\) elsewhere would then
give a sequence tending to infinity that contradicts their bound.

Increase \(g_0\) so that \(T_0\le K\log g_0\).
For \(0\le T<T_0\), monotonicity of \(N_g^{\rm ns}\) gives
\(U_g(T)\le e^{(1+\epsilon)(T_0-T)}U_g(T_0)\le C e^{(1+\epsilon)T_0}\).
This proves the uniform bound.
\end{proof}


\section{Intersecting tuples and the factorial moment comparison}
\label{int:section}

We sum over ordered tuples of distinct simple closed geodesics on $X_g$.
A tuple is \emph{intersecting} if two of its entries meet.
Write $i(\gamma_p,\gamma_q)$ for the geometric intersection number.
For bounded real measurable weights
$\mathbf v=(v_1,\ldots,v_r)$ supported in $(0,R]$ with $R>0$, put
\[
 P=\prod_{i=1}^r\|v_i\|_\infty,\qquad
 \mathcal B_r^\cap(g,R;\mathbf v)=
 \mathbb E_g\!
 \sum_{\substack{\gamma_1,\ldots,\gamma_r\ {\rm distinct}\\
                  \exists p<q:\ i(\gamma_p,\gamma_q)>0}}
       \prod_{i=1}^r|v_i(\ell_{\gamma_i})|.
\]

\begin{proposition}\label{prop:intersecting}
There is a universal constant $C>1$ with the following property.
For $r\ge2$, $R>0$ and weights as above, if
\begin{equation}\label{int:genus-gate}
 g\ge [C(r+1)(R+1)]^C,
\end{equation}
then
\begin{equation}\label{int:full-bound}
 \mathcal B_r^\cap(g,R;\mathbf v)
 \le \frac{P}{g}e^{2rR}
       [C(r+1)(R+1)]^{C(r+1)}.
\end{equation}
\end{proposition}

For $r=2$, $R=R(g)\to\infty$ and $R\le C_0\log g$ with $C_0>0$ fixed,
Wu and Xue \cite[Theorem~58]{WX25} give the sharper bound
$\mathcal B_2^\cap(g,R;\mathbf v)\ll_{C_0,\epsilon} Pe^{(2+\epsilon)R}/g$
for $0<\epsilon<2$.  Each contributing pair has total length at most
$2R$ and weight at most $P$, so their estimate applies with cutoff $2R$
and exponent $1+\epsilon/2$.

We group the tuples by the total complexity $K$ of their supports
and associate to each tuple a collection of subsurfaces and disjoint
geodesics, called a configuration. For fixed $K$ we bound the number
of ordered tuples that a single configuration can carry and estimate
the expected number of configurations of each type.
Summing over $K$ then proves Proposition~\ref{prop:intersecting}.

\subsection{The supporting subsurfaces and the area bound}

Fix an ordered tuple $\boldsymbol\gamma$ of distinct simple closed
geodesics on a closed hyperbolic surface $X$. The intersection graph
has one vertex for each geodesic and an edge for each intersecting pair.
For each connected component let $\Gamma_j$ be the union of its geodesics.
Choose pairwise disjoint closed regular neighborhoods $N_j$ of the $\Gamma_j$.
Adjoin to each $N_j$ the closures of the disk components of $X\setminus N_j$
to obtain the filled support $S_j$ of $\Gamma_j$. Its isotopy class is independent
of the choice of $N_j$ for sufficiently small regular neighborhoods.
Define the total support complexity by
\begin{equation}\label{int:complexity-definition}
 K=K(\boldsymbol\gamma)=\sum_j|\chi(S_j)|.
\end{equation}
We leave the complementary annuli unfilled at this stage.
An isolated vertex gives an annular support and contributes zero to $K$.
If two curves in $\Gamma_j$ intersect, then $\chi(S_j)<0$.  Indeed, an
essential curve cannot lie in a disk, and distinct essential simple
curves in an annulus have zero geometric intersection number.
Thus $K\ge1$ exactly when the tuple contains an intersecting pair.

Let $D$ be a closed disk added to $N_j$ and fix $k\ne j$.
Since $N_k$ is connected, is disjoint from $\partial D$ and contains
an essential closed curve, it lies outside $D$. By symmetry, each disk
added to $N_k$ is disjoint from $N_j$ and hence from $\partial D$.
Its boundary lies in $N_k$, so the disk itself lies outside $D$.
Thus the supports $S_j$ are pairwise disjoint. Their boundary circles
are essential. A null-homotopic circle would bound a disk on the side
away from $\Gamma_j$, since $\Gamma_j$ contains an essential curve.
Such a disk has already been filled. Let $L_{\partial}$ be the sum of the
lengths of the geodesic representatives, with one term per boundary
circle even when two representatives coincide. Then
\begin{equation}\label{int:boundary-length}
 L_{\partial}
 \le 2\sum_i\ell_{\gamma_i}.
\end{equation}
Take strips of width $\varepsilon$ along the edges of each $\Gamma_j$
and collars of the same width about isolated geodesics. In vertex disks
of radius $O(\varepsilon)$, smooth the boundary with arcs of total length
$O(\varepsilon)$ for the fixed tuple. Each edge and each isolated
geodesic contributes twice its length to the limiting perimeter.
Filling disks and straightening the remaining boundary circles cannot
increase it. This extends the estimate in
\cite[Definition~4.1 and Lemma~4.4]{AMI} to a union of curves.

\begin{lemma}\label{int:area-complexity}
For a tuple of distinct simple closed geodesics on a closed hyperbolic
surface, let $I_\cap$ consist of the indices $i$ for which $\gamma_i$
meets another geodesic in the tuple. Then
\begin{equation}\label{int:complexity-length}
 \pi K(\boldsymbol\gamma)
 \le \sum_{i\in I_\cap}\ell_{\gamma_i}
 \le \sum_i\ell_{\gamma_i}.
\end{equation}
In particular, if all lengths are at most $R$, then
$K\le\lfloor rR/\pi\rfloor$.
\end{lemma}

\begin{proof}
Fix a component of the intersection graph containing an edge.  Write $\Gamma=\Gamma_j$, $S=S_j$,
and let $\ell(\Gamma)$ be the sum of the lengths of the geodesics in
$\Gamma$.  Each of these geodesics has zero geometric intersection
number with every boundary circle of $S$.  Since each meets another
geodesic of $\Gamma$, none can represent a boundary class, even in $X$.
Thus the geodesic representatives of the boundary circles are disjoint
from $\Gamma$.

Shrink the regular neighborhood of $\Gamma$ so that $S$ is disjoint from
these representatives, which are essential and hence cannot lie in any
of the added disks. Each boundary circle and its representative cobound
an annulus $A$. The connected interior of $S$ is disjoint from
$\partial A$. If it met the interior of $A$, it would lie there.
This is impossible since $\Gamma$ contains two curves with positive
geometric intersection number. Thus the interior of $A$ is disjoint
from $S=\overline{\operatorname{int} S}$. Let $\mathcal G$ be the union
of the geodesic representatives of the boundary circles of $S$.
Distinct representatives are disjoint, so any representative meeting
the interior of $A$ would lie there and hence coincide with the geodesic
boundary of $A$. Since $\partial A\subset S\cup\mathcal G$, the interior
of $A$ is a component of $X\setminus(S\cup\mathcal G)$. Its closure
meets $S$ in exactly the original boundary circle. Thus distinct
boundary circles give annuli with disjoint interiors.

Cut $X$ once along each distinct representative. If two boundary circles
of $S$ have the same representative, their collars end on opposite
copies of that geodesic in the cut surface. The component $Y$ containing
$\Gamma$ is $S$ with these collars attached, so $\chi(Y)=\chi(S)$.
If $\partial S$ is empty, take $Y=X$. Thus
$\Gamma$ fills $Y$, with complementary regions consisting of disks
and annuli adjacent to its boundary components.

Huang \cite[Lemma~6.1]{Huang26} proves the area and perimeter estimates
for such a filling graph. We recall the area argument to keep track
of the boundary copies.
Write $\kappa=|\chi(Y)|$.  Gauss--Bonnet gives
$\operatorname{area}(Y)=2\pi\kappa$.  Choose closed regular
neighborhoods $U_\varepsilon$ of $\Gamma$ in the interior of $Y$
with smooth boundary such that
\[
 \operatorname{area}(U_\varepsilon)\longrightarrow0,\qquad
 \ell(\partial U_\varepsilon)\longrightarrow2\ell(\Gamma).
\]
The strips and vertex disks in the proof of \eqref{int:boundary-length}
have area $O(\varepsilon)$ in total. The perimeter limit holds even
when several geodesics meet at one vertex, since no two share a segment.
The components of $Y\setminus\operatorname{int} U_\varepsilon$ are
disks and annuli with smooth boundary, each annulus adjacent to $\partial Y$.

A disk lifts to the hyperbolic plane.  In the upper half-plane metric,
the field $V=-y\partial_y$ has norm one and divergence one, so the
disk's area is at most its boundary length.

The projection of a boundary annulus to $X$ lifts to the cyclic cover
determined by its geodesic boundary, since that circle generates the
fundamental group of the annulus. The lift takes the circle to the
core of the cylinder.
In signed Fermi coordinates about a lift of the core geodesic, write
\[
 ds^2=dt^2+\cosh^2t\,du^2,\qquad
 V=\tanh t\,\partial_t.
\]
The generator of the cyclic group translates $u$, so $V$ descends
to the cylinder.  It satisfies $|V|\le1$, vanishes at $t=0$, and has
divergence
\[
 \frac{1}{\cosh t}\frac{d}{dt}(\cosh t\tanh t)=1.
\]
The lift is locally isometric, so the pullback of $V$ to the annulus
has norm at most one and divergence one. Its flux through the boundary
component in $\partial Y$ is zero. Applying the divergence theorem on
the annulus itself bounds its area by the length of its boundary
component in $\partial U_\varepsilon$.

When $Y=X$, all complementary regions of $\Gamma$ are disks.
Summing over the complementary regions counts each arc of
$\partial U_\varepsilon$ once.  Thus
$\operatorname{area}(Y\setminus\operatorname{int} U_\varepsilon)\le\ell(\partial U_\varepsilon)$.
Letting $\varepsilon\to0$ gives $2\pi\kappa\le2\ell(\Gamma)$.
Summing over the components containing an edge proves the lemma.
\end{proof}

For the closed case see \cite[proof of
Proposition~4.2]{GWW25}.  Nie, Wu and Xue \cite[proof of Lemma~15]{NWX23}
treat the boundary annuli by doubling across the geodesic boundary.

Huang \cite[Lemma~6.2]{Huang26} considers ordered tuples of distinct
primitive geodesics with connected union at the length cutoff
$\log g-\log\log g+s_0$, with $s_0$ fixed. The lemma bounds the expected
number of such tuples whose filled core has absolute Euler characteristic
at least a prescribed integer. The tuple size, this threshold and the
number of additional primitive geodesics allowed are fixed. Here we
bound the contribution at each $K$ with explicit dependence on $r$ and $R$.

\subsection{Adjoining complementary annuli}

For the area bound we kept both boundary copies whenever two circles
of a support represented the same geodesic. For the cutting integral
we need mutually nonhomotopic curves.

Fix an intersecting tuple with $\ell_{\gamma_i}\le R$ for all $i$.
Adjoin to $\bigcup_j S_j$ the closures of all annular components of
its complement in $X$. An annulus may join two distinct supports,
connect two boundary circles of the same support or attach the collar
of an isolated geodesic to another support. Gluing annuli along circles
preserves the total Euler characteristic, so $K$ is unchanged.
All complementary components now have negative Euler characteristic.

The enlarged union itself has $a\ge1$ components of positive complexity,
of signatures $(h_i,n_i)$, and $b\ge0$ annular components. Each of these
annuli contains exactly one isolated geodesic of the tuple, since two
such geodesics would be freely homotopic. We cut along the cores of
these $b$ annular components. Put
\begin{equation}\label{int:signature-ledger}
 \kappa_i=2h_i-2+n_i,\quad
 K=\sum_{i=1}^a\kappa_i,\quad
 N=\sum_{i=1}^a n_i,\quad M=N+2b.
\end{equation}
The complement has $M$ boundary circles, including two for each
annular core. Each of the $a+b$ components of the enlarged union
contains at least one tuple entry, and
$n_i=\kappa_i+2-2h_i\le\kappa_i+2$. Hence
\begin{equation}\label{int:slot-bounds}
 a+b\le r,\qquad N\le K+2a,\qquad M\le K+2r.
\end{equation}
Assume $g\ge2K+8$ for the estimates at fixed $K$. Since $K<2g-2$,
no component is the entire surface and each $n_i\ge1$.

Cutting $X$ along the boundaries of the components of positive complexity
and the $b$ remaining annular cores leaves these components intact.
Each half of a cut annulus forms a collar on the adjacent complementary
piece. Thus every piece has negative Euler characteristic. An innermost
inessential cutting curve would bound a disk component, and two
consecutive parallel cutting curves would bound an annular component.
Hence the cutting curves are essential and mutually nonhomotopic.

Each component of positive complexity may contain several of the original
supports $S_j$. By a simultaneous ambient isotopy, straighten the boundaries
of these components and the $b$ remaining annular cores. This gives
disjoint embedded subsurfaces $Y_1,\ldots,Y_a$ with geodesic boundary
and $b$ disjoint simple closed geodesics
in their complement. We call this collection a configuration.
We count the embedded images in $X$, forgetting the numbering of
the subsurfaces and the order and orientations of the curves.

Let $x_1,\ldots,x_N$ be the lengths of the boundary components of the
$Y_i$ and $z_1,\ldots,z_b$ the lengths of the remaining annular
cores. Adjoining annuli removes boundary circles and creates none.
The two boundary circles of each remaining annulus
have the same geodesic representative, so \eqref{int:boundary-length} gives
\begin{equation}\label{int:length-domain}
 \sum_{\alpha=1}^N x_\alpha+2\sum_{\beta=1}^b z_\beta
 \le T:=2rR.
\end{equation}

The isotopy preserves the free homotopy classes of the tuple entries.
If the collar of an isolated geodesic is absorbed into $Y_i$, the
geodesic may lie in the interior of $Y_i$ or coincide with a boundary
component. As candidates for the tuple entries we therefore count
the nonperipheral primitive geodesics of length at most $R$ in the
$Y_i$, all their boundary components and the remaining annular cores.
Let $\widetilde Y_i$ be a component of the preimage of $Y_i$ in the
hyperbolic plane. It is convex, and the axis of each nontrivial
nonperipheral element of its stabilizer lies in its interior.
Thus the geodesic representatives of a nonperipheral class in $Y_i$
and in $X$ coincide.
A primitive geodesic of $X$ carried by $Y_i$ remains primitive in $Y_i$,
since a proper power in $\pi_1(Y_i)$ would also be a proper power in $\pi_1(X)$.

By \cite[Lemma~2.2]{AMI}, the number of nonperipheral primitive closed
geodesics of length at most $R$ in $Y_i$ is at most $205\kappa_i e^R$,
even when orientations are counted separately.
Since $a\le K$ and $N\le K+2a\le3K$, the number of candidates is at most
\begin{equation}\label{int:curve-pool}
 \sum_{i=1}^a(205\kappa_i e^R+n_i)+b
 \le (208K+b)e^R.
\end{equation}
For $g\ge2K+8$, every intersecting tuple of complexity $K$ with lengths
at most $R$ gives a configuration satisfying \eqref{int:slot-bounds}
and \eqref{int:length-domain}.  Allowing repeated choices and
including boundary curves longer than $R$ can only increase the count.
By \eqref{int:curve-pool}, each configuration accounts for at most
$\bigl[(208K+b)e^R\bigr]^r$ ordered tuples.

\subsection{Volume estimates for the subsurfaces and their complement}

For the $Y_i$ we use the polynomial bound below, since their volume
polynomials have degree at most $3K$ in the lengths. For the complementary
pieces the degrees can grow with $g$, so we use the exponential bound.
For stable signatures with $n\ge1$ we have \cite[(2.8)--(2.9)]{AMI}
\begin{equation}\label{int:boundary-volume}
 V_{h,n}(\mathbf x)
 \le (1+\max_\alpha x_\alpha)^{6h-6+2n}V_{h,n},
 \qquad
 V_{h,n}(\mathbf x)
 \le V_{h,n}\exp\!\left(\frac12\sum_\alpha x_\alpha\right).
\end{equation}
At zero boundary lengths we use the following two estimates.
The first holds for every stable signature. In the second, the comparison
constants are uniform over $h\ge2$ for $n=0$ and $h\ge1$ for $n=1$.
\begin{equation}\label{int:volume-size}
 V_{h,n}\le C^{2h+n}(2h+n)!,
 \qquad
 V_{h,n}\asymp
 h^{-1/2}(2h+n-3)!(4\pi^2)^{2h+n-3}\quad(n=0,1).
\end{equation}
The second estimate follows from \cite[Theorem~2.7]{HMT25} after
adjusting the constants for small genera.
For the first, set $s=2h-2+n$.
If $s\ge2$, \eqref{dis:convolution} with $q=1$ and the second estimate give
$V_{h,n}\le c_0\mathcal V_s\ll (4\pi^2)^{s-1}(s-1)!/\sqrt{s}$.
Increasing $C$ covers $(0,3)$ and $(1,1)$.

Fix the signatures of the $Y_i$ and the number $b$ of annular cores.
Label the $M$ complementary boundaries, one for each boundary of a
$Y_i$ and two for each core. A partition $\mathcal P$ of the labels
specifies which boundaries belong to the same complementary piece.
Fix an order on the labels and list the $c$ blocks by their least labels.
Write $d_j$ for the size of block $j$ and $g_j$ for the genus of its piece.
By additivity of Euler characteristic, the complementary pieces have
total complexity $t=2g-2-K$, which is at least two for $g\ge2K+8$.
For the sum over genera of stable complementary pieces,
\eqref{dis:convolution} with $q=c$ and $n_j=d_j$ gives
\begin{equation}\label{int:convolution}
 \frac1{V_g}\sum_{\mathbf g}\prod_{j=1}^c V_{g_j,d_j}
 \le c_0\left(\frac{D_0}{t}\right)^{c-1}\frac{\mathcal V_t}{V_g}.
\end{equation}
Here the sum runs over $\mathbf g=(g_1,\ldots,g_c)$ with
nonnegative integer entries satisfying
\begin{equation}\label{int:complement-complexity}
 2g_j-2+d_j\ge1\quad(1\le j\le c),\qquad
 \sum_{j=1}^c(2g_j-2+d_j)=t.
\end{equation}

For $g\ge2K+8$, the genus in the definition of $\mathcal V_t$ is
$g-K/2$ when $K$ is even and $g-(K+1)/2$ when $K$ is odd.  Both
are comparable to $g$. In either case the factorial in
\eqref{int:volume-size} is $(t-1)!=(2g-3-K)!$, so
\begin{equation}\label{int:factorial-ratio}
 \frac{\mathcal V_t}{V_g}
 \le C(4\pi^2)^{-K}
       \frac{(2g-3-K)!}{(2g-3)!}
 \le Cg^{-K}.
\end{equation}
The smallest of the $K$ factors left in the denominator is
$2g-2-K\ge g$. Since $c\le M$, we have $(D_0/t)^{c-1}\le D_0^{M-1}$.
To encode a partition, map each label to the least label in its block.
Substituting \eqref{int:factorial-ratio} into \eqref{int:convolution}
and summing over at most $M^M$ partitions gives
\begin{equation}\label{int:complement-sum}
 \frac1{V_g}
 \sum_{\mathcal P,\mathbf g}
       \prod_jV_{g_j,d_j}
 \le [C(M+1)]^{C(M+1)}g^{-K}.
\end{equation}
The volumes for the $Y_i$ satisfy
\[
 \prod_{i=1}^a V_{h_i,n_i}
 \le C^{K+2a}\prod_i(\kappa_i+2)!
 \le C^{K+2a}(K+2a)!.
\]
Using $a\le r$ and $M\le K+2r$ to combine this estimate with
\eqref{int:complement-sum}, we obtain
\begin{equation}\label{int:zero-coefficient}
 \frac{\prod_iV_{h_i,n_i}}{V_g}
 \sum_{\mathcal P,\mathbf g}\prod_jV_{g_j,d_j}
 \le [C(K+2r+2)]^{C(K+2r+2)}g^{-K}.
\end{equation}

For each partition, Nie, Wu and Xue \cite[Proposition~25]{NWX23}
bound the left side of \eqref{int:convolution} by $O_K(g^{-K})$ uniformly
in the positive boundary counts. Here \eqref{int:factorial-ratio} has an
absolute constant for $g\ge2K+8$, and \eqref{int:complement-sum}
shows the dependence on $M$ after summing over partitions.

\subsection{The cutting integral}

The \emph{type} of a configuration consists of the multiset of signatures
of the $Y_i$ and the number $b$ of additional geodesics.
Fix a type with $a\ge1$ and list its signatures as $(h_i,n_i)$, where
$n_i\ge1$ and $\kappa_i=2h_i-2+n_i\ge1$. Assume $a+b\le r$ and
$g\ge2K+8$, with $K$ as in \eqref{int:signature-ledger}.
Allow the cutoff $T>0$ in \eqref{int:length-domain} to vary.
Let $J_{\mathbf h,\mathbf n,b}(g,T)$ be the expected number of
unlabelled configurations of this type.
We require the boundary components of the $Y_i$ and the additional geodesics
to be mutually nonhomotopic and all complementary pieces after cutting
to have negative Euler characteristic. The boundary lengths $x_\alpha$
of the $Y_i$ and the lengths $z_\beta$ of the additional geodesics must
satisfy $\sum_\alpha x_\alpha+2\sum_\beta z_\beta\le T$.
At $T=2rR$ we count all configurations of this type satisfying these
conditions, whether or not they carry a contributing tuple.

Each of the $N+b$ cutting curves has one length and one twist.
The list $\mathbf u$ of $M=N+2b$ complementary boundary lengths
contains each $x_\alpha$ once and each $z_\beta$ twice.
Order the subsurfaces according to the prescribed list of signatures.
Label the boundary components of $Y_i$ by $(i,1),\ldots,(i,n_i)$ and
orient each so that $Y_i$ lies on its left. Label and orient the $b$ additional
geodesics. Only these $b$ orientations can be chosen freely.
After cutting along all $N+b$ curves, we recover each $Y_i$
as the component on the left of the curve labelled $(i,1)$, since
$n_i\ge1$. If a signature $s$ occurs $m_s$ times, there are $m_s!$ ways
to assign the corresponding subsurfaces to those positions. Thus each configuration on $X$ admits
exactly $2^b\,b!\prod_{i=1}^a n_i!\prod_s m_s!$ labellings and orientations.
Dividing the measurable labelled count by this number gives the unlabelled
count. For an upper bound we retain all choices.
Let $\mathbf x^{(i)}$ and $\mathbf u^{(j)}$ be the boundary-length
vectors of $Y_i$ and the $j$th complementary piece, respectively.

Each boundary of $Y_i$ is paired with the complementary boundary
carrying the same label. For each additional geodesic, the labels
$(\beta,+)$ and $(\beta,-)$ distinguish its two sides and specify the
pair to be glued. With these pairings fixed, each partition and
assignment of genera giving a connected gluing determines a single
mapping class group orbit by the classification of oriented surfaces
with labelled boundary components.

In each such orbit we count the labelled, oriented multicurves
satisfying the length constraint. By Mirzakhani's integration formula
\cite[Theorem~2.5]{AMI}, the expected count is the integral of the
following expression over positive lengths with
$\sum_\alpha x_\alpha+2\sum_\beta z_\beta\le T$.
\begin{equation}\label{int:cutting-integrand}
 \frac1{V_g}
 \prod_iV_{h_i,n_i}(\mathbf x^{(i)})
 \prod_jV_{g_j,d_j}(\mathbf u^{(j)})
 \prod_{\alpha=1}^N x_\alpha\,dx_\alpha
 \prod_{\beta=1}^b z_\beta\,dz_\beta.
\end{equation}

As in \eqref{dis:connected-cutting}, monotone convergence allows
lengths arbitrarily close to zero. Integrating the twists gives the
length factors in \eqref{int:cutting-integrand}.
Our convention for $V_{1,1}$ accounts
for each once-holed torus \cite[Remark~2.7]{AMI}.
Summing these integrals over the connected gluings bounds
$J_{\mathbf h,\mathbf n,b}(g,T)$ from above. By nonnegativity
we may now include all partitions and genus assignments satisfying
\eqref{int:complement-complexity}. For related applications see
\cite[Section~5.5 and the proof of Proposition~6.4]{AMI}.

The product of the volume polynomials for the $Y_i$ has degree
$\sum_i(6h_i-6+2n_i)=3K-N$ in the boundary lengths.
Since the complementary boundary lengths sum to at most $T$,
\eqref{int:boundary-volume} gives
\[
 \prod_iV_{h_i,n_i}(\mathbf x^{(i)})
 \le (1+T)^{3K-N}\prod_i V_{h_i,n_i},
 \qquad
 \prod_jV_{g_j,d_j}(\mathbf u^{(j)})
 \le e^{T/2}\prod_j V_{g_j,d_j}.
\]
The integration domain lies in $[0,T]^{N+b}$, and
$\int_0^T u\,du=T^2/2\le(1+T)^2$. Hence
\[
 \int_{\sum x_\alpha+2\sum z_\beta\le T}
       \Bigl(\prod_\alpha x_\alpha\Bigr)
       \Bigl(\prod_\beta z_\beta\Bigr)\,d\mathbf x\,d\mathbf z
 \le(1+T)^{2(N+b)}.
\]
Combining these bounds with \eqref{int:zero-coefficient} yields
\begin{equation}\label{int:configuration-count}
 J_{\mathbf h,\mathbf n,b}(g,T)
 \le [C(K+2r+2)]^{C(K+2r+2)}
       g^{-K}(1+T)^{3K+M}e^{T/2}.
\end{equation}
The exponent of $1+T$ is $(3K-N)+2(N+b)=3K+M\le4K+2r$
by \eqref{int:slot-bounds}.

We now use \eqref{int:configuration-count} to bound the contribution
of all tuples of complexity $K$.

\begin{lemma}\label{int:exact-complexity}
Let $r\ge2$ and $R>0$. For weights $\mathbf v$ as in
Proposition~\ref{prop:intersecting}, let $\mathcal B_{r,K}(g,R;\mathbf v)$ be the contribution to
$\mathcal B_r^\cap$ from tuples of total support complexity $K\ge1$.
There is a universal $c\ge1$ such that, whenever $g\ge2K+8$,
\begin{equation}\label{int:exact-bound}
 \mathcal B_{r,K}(g,R;\mathbf v)
 \le Pe^{2rR}(1+2rR)^{4K+2r}
       [c(K+2r+2)]^{c(K+2r+2)}g^{-K}.
\end{equation}
\end{lemma}

\begin{proof}
We first check that the complexity in \eqref{int:complexity-definition}
is measurable. For a fixed tuple of distinct marked simple curve classes,
the geometric intersection numbers determine the intersection graph. In a local trivialization over
Teichm\"uller space, the geodesic representatives vary continuously.
For nearby surfaces we can therefore choose the new regular neighborhoods
inside the interiors of the corresponding $S_j$. The disks we adjoin
also lie there, since any circle of $\partial S_j$ meeting such a disk
would lie inside it, contrary to essentiality. Write $S'_j$ for the new
filled supports. Each component of $S_j\setminus\operatorname{int}S'_j$
has nonpositive Euler characteristic because all its boundary circles
are essential. Additivity gives $-\chi(S'_j)\le-\chi(S_j)$. Thus the
complexity is upper semicontinuous and hence Borel, even at multiple
crossings. Inserting the indicator of $K(\boldsymbol\gamma)=K$ in the
weighted sum over the countably many marked tuples gives an invariant Borel
function that descends to moduli space through local finite quotient charts.

Sum the bound following \eqref{int:curve-pool} over configurations
on each surface and take expectations. Since each weight product is
at most $P$ in absolute value,
\[
 \mathcal B_{r,K}(g,R;\mathbf v)
 \le P e^{rR}
 \sum_{\substack{\text{types of complexity } K\\ a+b\le r}}
 (208K+b)^r J_{\mathbf h,\mathbf n,b}(g,2rR).
\]
We take one ordering of the signatures for each type.
The $r$th power already counts the choices in order, so no further
factor $r!$ occurs. Applying \eqref{int:configuration-count}
gives the exponential factor $e^{rR}e^{T/2}=e^{2rR}$.

We bound the number of types by counting ordered lists of signatures
together with the possible values of $b$. There are $2^{K-1}$
compositions of $K$ into positive parts.
For a composition with $a\le r$ parts, there are at most $r+1$
choices of $b$ satisfying $a+b\le r$.  For each part $\kappa_i$,
the relation $n_i=\kappa_i+2-2h_i\ge1$ allows at most $\kappa_i+2$
signatures. The number of ordered lists of signatures and choices
of $b$ is therefore at most
\[
 (r+1)2^{K-1}(K+2)^r.
\]
Since $b\le r$, the logarithm of the product of this bound and
$(208K+r)^r$ is $O((K+r+2)\log(K+r+2))$. Increasing $c$ in
\eqref{int:exact-bound} absorbs this product and proves the lemma.
\end{proof}

\subsection{Summation over the support complexity}

\begin{proof}[Proof of Proposition~\ref{prop:intersecting}]
Put $Q=\lfloor rR/\pi\rfloor$. By \eqref{int:complexity-length},
only $1\le K\le Q$ can contribute. If $Q=0$ the sum vanishes.
Otherwise assume $g\ge2Q+8$. Put $U=Q+2r+2$ and $S=1+2rR$.
For $1\le K\le Q$, replace the base $c(K+2r+2)$ in
\eqref{int:exact-bound} by $cU$, keeping the exponent unchanged.
The resulting bounds form a geometric progression in $K$ with ratio
$\beta=(cU)^cS^4/g$. Thus
\[
 \mathcal B_{r,K}\le Pe^{2rR}A_{r,R}\beta^K,\qquad
 A_{r,R}=(cU)^{c(2r+2)}S^{2r},
\]
where $c$ is the constant in Lemma~\ref{int:exact-complexity}.
For $\beta<1$, summing over $K$ and extending the series to infinity gives
\begin{equation}\label{int:sum-bound}
 \mathcal B_r^\cap
 \le \frac{P}{g}e^{2rR}
       \frac{(cU)^{c(2r+3)}S^{2r+4}}{1-\beta}.
\end{equation}

Put $Z=(r+1)(R+1)$. Since $U\le3Z$ and $S\le2Z$, we have
\[
 2Q+8\le 2U\le 6Z,\qquad
 \beta\le\frac{16(3c)^c Z^{c+4}}{g}.
\]
Thus for a sufficiently large universal $C$, \eqref{int:genus-gate}
implies both $g\ge2Q+8$ and $\beta\le1/2$.
Enlarging the same $C$ if necessary also gives
\[
 2(cU)^{c(2r+3)}S^{2r+4}\le(CZ)^{C(r+1)}.
\]
Equation \eqref{int:sum-bound} proves the proposition.
\end{proof}


\subsection{Comparison of factorial moments}

We combine the estimates for disjoint tuples in Section~\ref{dis:section}
with Proposition~\ref{prop:intersecting}.
The $r$th factorial moment measure of the Poisson random measure
$\Pi$ in \eqref{eq:geometric-variables} is $\nu^{\otimes r}$
\cite[Corollary~4.10]{LP17}. Thus the product of integrals in
\eqref{eq:factorial-main} is the corresponding weighted factorial moment.

\begin{theorem}[Quantitative comparison of weighted factorial moments]\label{thm:factorial}
There is a universal constant $C>1$ with the following property. Let $r\ge1$, $R>0$, and let $v_1,\ldots,v_r$ be bounded real measurable weights supported in $(0,R]$. Put $P=\prod_{i=1}^r\|v_i\|_\infty$. The sum below runs over ordered tuples of distinct geodesics. If
\[
g\ge[C(r+1)(R+1)]^C,
\]
then
\begin{equation}\label{eq:factorial-main}
\left|
\mathbb E_g\!\!\sum_{\substack{\gamma_1,\ldots,\gamma_r\in\mathcal C_{\mathrm{simp}}(X_g)\\
\text{all distinct}}}
\prod_{i=1}^r v_i(\ell_{\gamma_i})
-\prod_{i=1}^r\int_0^\infty v_i(x)\rho(x)\,dx
\right|
\le \frac{P}{g}e^{2rR}
[C(r+1)(R+1)]^{C(r+1)}.
\end{equation}
\end{theorem}

\begin{proof}
For disjoint tuples with connected complement, Proposition~\ref{prop:connected}
bounds the difference from the Poisson term by \eqref{dis:connected-weighted}.
For those with disconnected complement, Proposition~\ref{prop:disconnected}
bounds the absolute contribution by \eqref{dis:disconnected-weighted}.
Take $p_i=1$ in both estimates. For $r\ge2$, Proposition~\ref{prop:intersecting}
gives \eqref{int:full-bound} for tuples with an intersecting pair.
This class is empty for $r=1$. Since $e^{rR}\le e^{2rR}$, the triangle
inequality gives \eqref{eq:factorial-main} after increasing $C$ to cover
the prefactors and all three genus conditions.
\end{proof}


\section{Centered moments and Wasserstein bounds}
\label{sec:probability}

We pass from factorial moments (Theorem~\ref{thm:factorial}) to centered
mixed moments (Theorem~\ref{thm:centered}). For the prime geodesic count
we compare one fixed moment at a time. The Wasserstein bound requires
a uniform estimate for all orders up to \(n\) as \(n\) grows with \(g\).

\subsection{From factorial to centered moments}

\begin{proof}[Proof of Theorem~\ref{thm:centered}]
Write \(a_i=\|v_i\|_\infty\). We first compare uncentered moments,
then estimate the effect of changing the means.
Let \(\mathfrak P(J)\) denote the set of partitions of a finite set \(J\)
and \(\mathfrak b_n=|\mathfrak P(\{1,\ldots,n\})|\) the \(n\)th Bell
number, with \(\mathfrak b_0=1\).
We use \(\mathfrak b_n\le n^n\) for \(n\ge1\) and
\(\mathfrak b_j\le\mathfrak b_n\) for \(j\le n\).
The first inequality follows by mapping each element to the least
element of its block; the second follows by adjoining singleton blocks.
Fix a universal constant \(C_{\mathrm{fac}}\ge2\) for Theorem~\ref{thm:factorial}
and set
\[
 K_n(R)=[C_{\mathrm{fac}}(n+1)(R+1)]^{C_{\mathrm{fac}}(n+1)}.
\]
Choose \(C\) in \eqref{prob:centered-gate} large enough to meet the
genus conditions of Theorem~\ref{thm:factorial} for \(1\le r\le m\)
and of Corollary~\ref{prop:onepoint}.
For a nonempty \(J\subseteq\{1,\ldots,m\}\), expand
\(\prod_{i\in J}Y_g(v_i)\) and group indices assigned to the same
geodesic into a block. Distinct geodesics of equal length give
different blocks. For a partition \(\pi\in\mathfrak P(J)\) with
\(r\) blocks, put \(w_D=\prod_{i\in D}v_i\) for \(D\in\pi\).
Ordering the blocks by their least elements counts each assignment of
distinct geodesics in \(\mathcal C_{\mathrm{simp}}(X_g)\) exactly once,
so no extra factorial occurs. Since
\(\prod_{D\in\pi}\|w_D\|_\infty\le\prod_{i\in J}a_i\),
Theorem~\ref{thm:factorial} gives
\begin{equation}
 \left|
 \mathbb E_g\sum_{(\gamma_D)_{D\in\pi}\ {\rm ordered,\ distinct}}
       \prod_{D\in\pi} w_D(\ell_{\gamma_D})
 -\prod_{D\in\pi}\int w_D\,d\nu
 \right|
 \le \frac{K_r(R)}{g}e^{2rR}\prod_{i\in J}a_i.
 \label{prob:factorial-input}
\end{equation}

For \(J\subseteq\{1,\ldots,m\}\), define
\[
 M_g(J)=\mathbb E_g\prod_{i\in J}Y_g(v_i),\qquad
 M_P(J)=\mathbb E\prod_{i\in J}P(v_i),
 \qquad M_g(\varnothing)=M_P(\varnothing)=1.
\]
The deterministic count and Poisson moment bound following
\eqref{eq:geometric-variables} justify taking expectations for signed
weights. Thus
\begin{align}
 M_g(J)
 &=\sum_{\pi\in\mathfrak P(J)}
   \mathbb E_g
   \sum_{(\gamma_D)_{D\in\pi}\ {\rm ordered,\ distinct}}
      \prod_{D\in\pi}w_D(\ell_{\gamma_D}),
 \label{prob:raw-surface}\\
 M_P(J)
 &=\sum_{\pi\in\mathfrak P(J)}
      \prod_{D\in\pi}\int w_D\,d\nu.
 \label{prob:raw-poisson}
\end{align}
For \eqref{prob:raw-poisson}, group indices assigned to the same
point of the common Poisson process \(\Pi\) in
\eqref{eq:geometric-variables}. For each partition, apply the
factorial moment formula \cite[Corollary~4.10]{LP17} on \((0,R]\).

Let \(D_J=M_g(J)-M_P(J)\).  If \(|J|=n\ge1\), then
\begin{equation}
 |D_J|\le
 \frac{\mathfrak b_nK_n(R)}{g}
 \left(\prod_{i\in J}a_i\right)e^{2nR},\qquad
 |M_P(J)|\le
 \mathfrak b_n\left(\prod_{i\in J}a_i\right)e^{nR}.
 \label{prob:raw-bounds}
\end{equation}
For the first bound, sum \eqref{prob:factorial-input} over partitions,
each with at most \(n\) blocks. For the second, use
\(\int |w_D|\,d\nu\le e^R\prod_{i\in D}a_i\) by \eqref{dis:intensity-mass}.
Also \(D_\varnothing=0\).

Set \(\alpha_i=\mathbb E_gY_g(v_i)\), \(\beta_i=\int v_i\,d\nu\) and
\(q_R=C_0(1+R)^2\), where \(C_0\) denotes the constant \(C\) in
\eqref{dis:bounded-mean}. By that estimate and \(\nu((0,R])\le e^R\),
\begin{equation}
 |\alpha_i|\le 2a_i e^R,\qquad
 |\beta_i|\le a_i e^R,\qquad
 |\alpha_i-\beta_i|\le \frac{q_R}{g}a_i e^R.
 \label{prob:means}
\end{equation}
For \(K\subseteq\{1,\ldots,m\}\), write
\(\alpha_K=\prod_{i\in K}\alpha_i\) and
\(\beta_K=\prod_{i\in K}\beta_i\), with empty product one.
Set
\[
 {\cal D}_m:=
 \mathbb E_g\prod_{i=1}^m Z_g(v_i)
 -\mathbb E\prod_{i=1}^m Z_P(v_i).
\]
Expand both products. Adding and subtracting \(\alpha_{J^c}M_P(J)\)
in each signed summand gives
\begin{align}
 {\cal D}_m
 &=
 \sum_{J\subseteq\{1,\ldots,m\}}(-1)^{m-|J|}
       \alpha_{J^c}D_J
 \notag\\
 &\quad+
 \sum_{J\subseteq\{1,\ldots,m\}}(-1)^{m-|J|}
       (\alpha_{J^c}-\beta_{J^c})M_P(J)
 =: \mathcal D_m^{(1)}+\mathcal D_m^{(2)}.
 \label{prob:centering-identity}
\end{align}
The first sum compares uncentered moments with the \(\alpha_i\) fixed.
The second accounts for the change of means.
For \(n=|J|\ge1\), the summand in \(\mathcal D_m^{(1)}\) has absolute value at most
\[
 \frac{\prod_i a_i}{g}\,
 2^{m-n}\mathfrak b_nK_n(R)e^{(m+n)R}.
\]
Since \(D_\varnothing=0\) and \(n\le m\), summing over \(J\) and
using \(\sum_{n=1}^m\binom{m}{n}2^{m-n}=3^m-2^m\le3^m\) gives
\begin{equation}
 |\mathcal D_m^{(1)}|\le
 \frac{\prod_i a_i}{g}\,
 3^m\mathfrak b_mK_m(R)e^{2mR}.
 \label{prob:common-center}
\end{equation}
For \(|K|=k\ge1\), we change one mean at a time in the product
and use \eqref{prob:means} to obtain
\begin{equation}
 |\alpha_K-\beta_K|
 \le \frac{k\,2^{k-1}q_R}{g}
       \left(\prod_{i\in K}a_i\right)e^{kR}.
 \label{prob:mean-telescope}
\end{equation}
In the second sum of \eqref{prob:centering-identity}, take \(K=J^c\)
and \(k=m-|J|\). The term with \(k=0\) vanishes. Apply
\eqref{prob:mean-telescope} for \(k\ge1\), using \eqref{prob:raw-bounds}
for \(k<m\) and \(M_P(\varnothing)=1\) for \(k=m\).
Summing over \(K\) and using
\(\sum_{k=1}^m\binom{m}{k}k2^{k-1}=m3^{m-1}\), we obtain
\begin{equation}
 |\mathcal D_m^{(2)}|\le
 \frac{\prod_i a_i}{g}\,
 q_Rm3^{m-1}\mathfrak b_m e^{mR}.
 \label{prob:change-center}
\end{equation}
Substitute \eqref{prob:common-center} and \eqref{prob:change-center}
into \eqref{prob:centering-identity}. Since \(\mathfrak b_m\le m^m\),
the logarithm of \(\mathfrak b_m(3^m K_m(R)+q_Rm3^{m-1})\) is
\(O((m+1)\log((m+1)(R+1)))\). Increasing the universal constant
\(C\) therefore gives \eqref{prob:centered-bound}.
\end{proof}

\subsection{Weighted counts of prime geodesics and their iterates}

\begin{corollary}
\label{cor:prime-geodesic}
Let \(X=X(g)\to\infty\) and \(H=H(g)\) be deterministic and satisfy
\[
 \log X=o(\log g),\qquad
 \frac{H}{\log X}\longrightarrow\infty,\qquad 1\le H\le X.
\]
On the random surface \(X_g\), define
\[
 \Psi_g(X;H)
 =2\sum_{\substack{\gamma\ {\rm primitive}\\{\rm unoriented}}}
       \ell_\gamma\sum_{k\ge1}
       \mathbf1_{\{X<e^{k\ell_\gamma}\le X+H\}}.
\]
Each orientation of \(\gamma^k\) contributes the primitive length
\(\ell_\gamma\), giving the factor \(2\) in the sum over unoriented geodesics.
As \(g\to\infty\),
\[
 \frac{\Psi_g(X;H)-H}{\sqrt{2H\log X}}
 \xrightarrow{\ d\ }N(0,1).
\]
\end{corollary}

\begin{proof}
Put \(u=\log X\), \(R=\log(X+H)=u+O(1)\),
\(s=\sqrt{2Hu}\), and
\[
 w_{X,H}(x)
 =2x\left(\left\lfloor\frac Rx\right\rfloor
             -\left\lfloor\frac ux\right\rfloor\right),
 \qquad v=\frac{w_{X,H}}s.
\]
The difference of the two floors counts the integers \(k\ge1\) with
\(u<kx\le R\). Thus \(Y_g(w_{X,H})\) is the contribution of simple
primitive geodesics and their iterates to \(\Psi_g(X;H)\).
The weight \(w_{X,H}\) is measurable, vanishes for \(x>R\), and
satisfies \(0\le w_{X,H}(x)\le2x\lfloor R/x\rfloor\le2R\).
Theorem~\ref{thm:centered} allows such discontinuous weights even
when they do not vanish near zero. Moreover,
\[
 \|v\|_\infty\le\frac{2R}s
 =O\!\left(\sqrt{\frac{\log X}{H}}\right)\longrightarrow0.
\]

On \((0,\infty)\), \(w_{X,H}\) and \(\nu\) agree with Leung's
\(f_{X;H}\) and \(\nu_{\rm MP}\), respectively.
Writing \(\mu=\int w_{X,H}\,d\nu\), we obtain from
\cite[Lemmas~3.1--3.2]{L26}
\[
 \mu=H+O(HX^{-1/2}),\qquad
 \int w_{X,H}^2\,d\nu
 =2H\log X+
 O\!\left(\frac{H^2}{X}+\frac{H\log^2X}{\sqrt X}\right).
\]
Dividing by \(s\) and \(s^2\), respectively, and using \(H\le X\), we get
\[
 \frac{\mu-H}{s}=O\!\left(\sqrt{\frac{H}{Xu}}\right)=o(1),\qquad
 \int v^2\,d\nu=1+O\!\left(\frac{H}{Xu}+\frac{u}{\sqrt X}\right)=1+o(1).
\]
In the expansion of \(\mathbb E[Z_P(v)^m]\) for fixed \(m\ge1\),
centering cancels precisely the partitions with singleton blocks
in \eqref{prob:raw-poisson}, as shown in Lemma~\ref{lem:poisson-moments}
below. Each
pair contributes \(\int v^2\,d\nu\to1\), while a block of size \(j\ge3\)
contributes at most
\[
 \|v\|_\infty^{j-2}\int v^2\,d\nu\longrightarrow0
\]
in absolute value. Since the sum is finite, \(\mathbb E[Z_P(v)^m]\)
tends to the number of pairings of \(m\) indices. This is the \(m\)th
standard Gaussian moment and is zero for odd \(m\).

For each fixed \(m\ge2\), the genus condition in
Theorem~\ref{thm:centered} holds eventually, since \(R=o(\log g)\).
Applying the theorem to \(m\) copies of \(v\) gives
\[
 \left|\mathbb E_g[Z_g(v)^m]-\mathbb E[Z_P(v)^m]\right|
 \le
 \frac{\|v\|_\infty^m}{g}\,
 e^{2mR}[C(m+1)(R+1)]^{C(m+1)}
 \le g^{-1+o(1)}.
\]
Both first moments vanish by centering. Since the Gaussian law is
determined by its moments, \(Z_g(v)\) converges in distribution
to \(N(0,1)\).

Let \(D_g=\Psi_g(X;H)-Y_g(w_{X,H})\) be the nonnegative contribution
of non-simple primitive geodesics and their iterates. Then
\[
 \frac{\Psi_g(X;H)-H}{s}
 =Z_g(v)+\frac{\mathbb E_gY_g(w_{X,H})-\mu}{s}
        +\frac{\mu-H}{s}+\frac{D_g}{s}.
\]
Since \(w_{X,H}\ge0\), \eqref{dis:onepoint-test} in
Corollary~\ref{prop:onepoint} with \(p=1\) gives
\[
 \frac{|\mathbb E_gY_g(w_{X,H})-\mu|}{s}
 \le\frac{C(1+R)^2\mu}{gs}=o(1),
\]
using \(\mu=O(H)\), \(H\le X=g^{o(1)}\), and \(R=o(\log g)\).
Since \(w_{X,H}\le2R\) and \(R=o(\log g)\),
Lemma~\ref{sp:nonsimple-count} with \(K=\epsilon=1\) gives, for all
sufficiently large \(g\),
\[
 \frac{\mathbb E_gD_g}{s}
 \le\frac{2R}{s}N_g^{\rm ns}(R)
 \le\frac{CR}{gs}e^{2R}=o(1).
\]
Thus \(D_g/s\to0\) in \(L^1\) and hence in probability.
The result follows by Slutsky's theorem.
\end{proof}

\subsection{Compensated Poisson integrals}

\begin{lemma}[Mixed moments of compensated Poisson integrals]
\label{lem:poisson-moments}
For \(m\ge1\), let \(v_1,\ldots,v_m\) be bounded real measurable
weights supported in \((0,R]\) for some \(R>0\). Then
\begin{equation}
 \mathbb E\prod_{i=1}^m Z_P(v_i)
 =
 \sum_{\pi\in\mathfrak P_{\ge2}(\{1,\ldots,m\})}
      \prod_{D\in\pi}\int\prod_{i\in D}v_i(x)\,d\nu(x),
 \label{prob:poisson-moments}
\end{equation}
where \(\mathfrak P_{\ge2}\) denotes the set of partitions in which
every block has at least two elements. Taking \(m=2\) with
\(v_1=u\) and \(v_2=v\) gives
\(\operatorname{Cov}(P(u),P(v))=\int uv\,d\nu\).
\end{lemma}
\begin{proof}
Insert \eqref{prob:raw-poisson} into the expansion of the centered
product. For a partition with \(s\) singleton blocks, each singleton
comes either from \eqref{prob:raw-poisson} or from a subtracted mean.
The coefficient of this partition is
\(\sum_{j=0}^s(-1)^j\binom{s}{j}\), which is zero for \(s>0\) and
one for \(s=0\).
\end{proof}

The proof of Theorem~\ref{thm:spectral} requires bounds explicit
in the moment order.
Fix \(L\ge2\) and \(A>0\), and let \(B>0\) be the Fourier support
parameter from Section~\ref{sec:conventions}. Set
\begin{equation}\label{eq:envelope-class}
\begin{gathered}
A_L(x)=\frac{\mathbf1_{[e^{-L},BL]}(x)}{L}
\begin{cases}
1-\log x,&0<x\le1,\\
xe^{-x/2},&x>1,
\end{cases}
\\
\mathcal W_L(A)=\{v:\ v\text{ real measurable},\ |v|\le A A_L\}.
\end{gathered}
\end{equation}
By Lemma~\ref{lem:kernel}, the truncated geodesic weight \(w_{L,\tau}\)
belongs to \(\mathcal W_L(A)\) for \(A=32\|F\|_\infty\).
Each \(v\in\mathcal W_L(A)\) vanishes outside \([e^{-L},BL]\) and satisfies
\(\|v\|_\infty\le3A/2\le2A\), since \((1+L)/L\le3/2\) and
\(xe^{-x/2}\le 2/e\).
Set
\begin{equation}
 b=\frac{A}{L},\qquad
 V=A^2\left(\frac{5}{4L^2}+\frac{B^2}{4}\right).
 \label{prob:bernstein-parameters}
\end{equation}
Here \(V\) bounds the variance of \(Z_P(v)\). Although \(|v|\) can
be of order \(A\) near \(e^{-L}\), integration against \(\nu\) gives
the smaller scale \(b=A/L\) in the bounds for higher powers.

\begin{lemma}[Bernstein bounds]
\label{lem:bernstein}
Let \(v\in\mathcal W_L(A)\). Then
\begin{align}
 \int |v|^k\,d\nu&\le \frac{k!}{2}Vb^{k-2},
    && k\in\mathbb N,\ k\ge2,\label{prob:integrated-powers}\\
 \log\mathbb E e^{sZ_P(v)}
 &\le\frac{Vs^2}{2(1-b|s|)},
    && s\in\mathbb R,\ b|s|<1,\label{prob:bernstein-mgf}\\
 \|Z_P(v)\|_p
 &\le2\sqrt{Vp}+3bp
 \le3A\sqrt{1+B^2}\left(\sqrt p+\frac pL\right),
    && p\in\mathbb R,\ p\ge1.\label{prob:poisson-moment-bound}
\end{align}
\end{lemma}

\begin{proof}
For \(0<x\le1\), \(\rho(x)=(\cosh x-1)/x\le x\).
Thus \(\int_{(0,1]}|v|^k\,d\nu\le b^k I_k\), where
\[
 I_k=\int_0^1x(1-\log x)^k\,dx
     =\int_0^\infty(1+y)^ke^{-2y}\,dy.
\]
We have \(I_0=1/2\). Integration by parts gives
\(I_k=1/2+(k/2)I_{k-1}\) for \(k\ge1\), so \(I_2=5/4\).
For \(a_k=I_k/k!\),
\[
 a_{k+1}=\frac{a_k}{2}+\frac{1}{2(k+1)!}.
\]
Since \(a_k\ge1/(2k!)\ge1/(k+1)!\) for \(k\ge1\),
the sequence \(a_k\) is nonincreasing from \(k=1\).
Consequently \(I_k/k!\le5/8\) for \(k\ge2\), and
\[
 \int_{(0,1]}|v|^k\,d\nu
 \le\frac{k!}{2}\frac{5b^2}{4}b^{k-2}.
\]
For \(x>1\), \eqref{eq:envelope-class} gives
\(|v(x)|\le bxe^{-x/2}\le2b/e<b\). Also
\[
 e^{-x}(\cosh x-1)=\tfrac12(1-e^{-x})^2\le\tfrac12 .
\]
If \(BL>1\), then
\[
 \int_{(1,\infty)}v^2\,d\nu
 \le\frac{b^2}{2}\int_1^{BL}x\,dx
 \le\frac{A^2B^2}{4}.
\]
If \(BL\le1\), this contribution is zero.  For higher powers,
multiply the same estimate by \(b^{k-2}\) and use \(k!/2\ge1\).
This proves \eqref{prob:integrated-powers}.

Let \(I=(0,BL]\). Conditional on \(\Pi(I)=j\), the points in \(I\)
have the distribution of \(j\) independent samples from
\(\nu|_I/\nu(I)\), with order ignored \cite[Proposition~3.8]{LP17}.
Averaging \(e^{sP(v)}\) over these samples and the Poisson count,
then subtracting \(s\int v\,d\nu\) from the logarithm, gives
for every real \(s\)
\begin{equation}
 \log\mathbb E e^{sZ_P(v)}
 =\int(e^{sv}-1-sv)\,d\nu.
 \label{prob:poisson-exponential}
\end{equation}
Since \(v\) is bounded and \(\nu((0,BL])<\infty\), we may integrate
the exponential series term by term. For \(b|s|<1\),
\eqref{prob:integrated-powers} bounds the resulting series in absolute
value by \(\tfrac12Vs^2\sum_{j\ge0}(b|s|)^j\), proving
\eqref{prob:bernstein-mgf}.
For \(u>0\), take
\(s=\sqrt{2u/V}/(1+b\sqrt{2u/V})\). Then \(0<bs<1\) and
\[
 s\bigl(\sqrt{2Vu}+bu\bigr)-\frac{Vs^2}{2(1-bs)}=u.
\]
By Chernoff's inequality for both signs (and trivially for \(u=0\)),
\begin{equation}
 \mathbb P\{|Z_P(v)|\ge\sqrt{2Vu}+bu\}\le2e^{-u},
 \qquad u\ge0.
 \label{prob:bernstein-tail}
\end{equation}

Let \(E\) have the exponential distribution with mean one and set
\(U=E+\log 2\). Since \(\mathbb P(U>u)=\min(1,2e^{-u})\) for
\(u\ge0\) and \(u\mapsto\sqrt{2Vu}+bu\) is increasing,
\eqref{prob:bernstein-tail} implies that \(|Z_P(v)|\) is
stochastically dominated by \(\sqrt{2VU}+bU\).
For an even integer \(q\ge2\), we have
\(\|\sqrt U\|_q=\|U\|_{q/2}^{1/2}\). Applying Minkowski's inequality
to \(E+\log 2\) in \(L^{q/2}\) and \(L^q\) and using
\(\|E\|_r=(r!)^{1/r}\le r\) for integers \(r\ge1\), we obtain
\[
 \|Z_P(v)\|_q
 \le\sqrt{V(q+2\log2)}+b(q+\log2)
 \le\sqrt{2Vq}+\tfrac32bq.
\]
For real \(p\ge1\), choose \(q=2\lceil p/2\rceil\le2p\)
and use monotonicity of \(L^p\) norms.  This proves the first
inequality in \eqref{prob:poisson-moment-bound}.
Finally,
\(2\sqrt V\le A\sqrt{B^2+5/4}\le3A\sqrt{1+B^2}\)
and \(3b=3A/L\), proving the second.
\end{proof}

\subsection{Jackson approximation and tail bounds}

Given moments through order \(n\), we use Jackson's method to approximate
Lipschitz functions on a bounded interval by polynomials of degree at most
\(d=n/2-2\). The first \(d\) moments control the difference of polynomial
expectations, and the \(n\)th absolute moments control the tails.
We construct the polynomial in the Chebyshev basis. To use ordinary
moments we bound the sum of the absolute values of its monomial coefficients.
For related estimates see \cite[Section~3, Fact~12]{MMRS25} and
\cite[Section~4, Lemmas~5--6]{AV25}.

\Needspace{10\baselineskip}
\begin{lemma}[A Wasserstein bound from finitely many moments]
\label{lem:jackson}
Let \(X,Z\) be real random variables with finite absolute moments
of order \(n\in4\mathbb N\), \(n\ge8\).  Suppose
\[
 |\mathbb EX^j-\mathbb EZ^j|\le\delta\quad(1\le j\le n),
 \qquad \mathbb E|Z|^n\le H^n,
\]
where \(\delta,H\ge0\), and set \(Q=\max(1,H)\).
Then
\begin{equation}
 W_1(\mathcal L(X),\mathcal L(Z))
 \le\frac{768Q}{n}+48Q2^{-n}+4Q\delta3^{n/2}.
 \label{prob:jackson-w1}
\end{equation}
The variables need not be centered or defined on a common probability
space.
\end{lemma}

\begin{proof}
Put \(m=n/4\ge2\), \(d=2m-2\) and \(r=4Q\). Let
\(h\colon\mathbb R\to\mathbb R\) be \(1\)-Lipschitz. Subtracting
\(h(0)\) leaves the difference of expectations unchanged, so we may
assume \(h(0)=0\). Then \(|h(x)|\le |x|\).

To approximate \(h\) on \([-r,r]\), write \(x=r\cos\theta\).
The function \(q(\theta)=h(r\cos\theta)\) is even, bounded by \(r\)
in absolute value and \(r\)-Lipschitz for circular distance.
An even trigonometric polynomial of degree at most \(d\) in \(\theta\)
is a polynomial of degree at most \(d\) in \(x\). On \([-\pi,\pi]\), define
\[
 F_m(t)=\left(\frac{\sin(mt/2)}{\sin(t/2)}\right)^4,\qquad
 {\cal A}_m=\frac1{2\pi}\int_{-\pi}^{\pi}F_m(t)\,dt,\qquad
 J_m=F_m/{\cal A}_m,
\]
with values at the removable singularities defined by continuity.
The kernel \(J_m\) is nonnegative and even.
The identity
\[
 \left(\frac{\sin(mt/2)}{\sin(t/2)}\right)^2
 =\sum_{j=-(m-1)}^{m-1}(m-|j|)e^{ijt}
\]
shows that \(F_m\) has degree \(d\) and
\[
 {\cal A}_m=m^2+2\sum_{j=1}^{m-1}j^2
             =\frac{m(2m^2+1)}3\ge\frac23m^3.
\]
Moreover,
\[
 \left|\frac{\sin(mt/2)}{\sin(t/2)}\right|
 \le\min\{m,\pi/|t|\}\qquad(0<|t|\le\pi).
\]
Splitting the integral at \(|t|=1/m\) gives
\[
 \frac1{2\pi}\int_{-\pi}^{\pi}|t|F_m(t)\,dt
 \le\frac{m^2}{2\pi}+\frac{\pi^3m^2}{2},
\]
and hence
\begin{equation}
 \frac1{2\pi}\int_{-\pi}^{\pi}|t|J_m(t)\,dt
 \le\frac{3(1+\pi^4)}{4\pi m}<\frac{24}{m}.
 \label{prob:jackson-kernel}
\end{equation}

Define the normalized circular convolution
\[
 q_m(\theta)=\frac1{2\pi}\int_{-\pi}^{\pi}
                   q(\theta-t)J_m(t)\,dt.
\]
It is an even trigonometric polynomial of degree at most \(d\).
Positivity, normalization, and
\eqref{prob:jackson-kernel} give
\(\|q_m\|_\infty\le r\) and
\(\|q-q_m\|_\infty\le24r/m\).
Write \(q_m(\theta)=\sum_{j=0}^d c_j\cos(j\theta)\). The Fourier
coefficient formulas give \(|c_0|\le r\) and \(|c_j|\le2r\) for
\(1\le j\le d\). Let \(T_j\) be the Chebyshev polynomial of the first
kind of degree \(j\), and set
\[
 P(x)=\sum_{j=0}^d c_jT_j(x/r).
\]
Since \(T_j(\cos\theta)=\cos(j\theta)\), we have
\(P(r\cos\theta)=q_m(\theta)\) and hence
\begin{equation}
 \sup_{|x|\le r}|h(x)-P(x)|\le24r/m.
 \label{prob:jackson-approximation}
\end{equation}
The recurrence \(T_{j+1}(x)=2xT_j(x)-T_{j-1}(x)\),
with \(T_0=1\), \(T_1=x\), gives
\(\|T_j\|_{\mathrm{coeff},1}\le3^j\), where this norm is the sum
of the absolute values of the monomial coefficients.
The induction step uses \(2\cdot3^j+3^{j-1}\le3^{j+1}\) for \(j\ge1\).
Since \(r\ge1\), replacing \(x\) by \(x/r\) cannot increase this norm.
The constant term cancels in the difference of expectations. Thus
\begin{equation}
 \|P\|_{\mathrm{coeff},1}
 \le r\Bigl(1+2\sum_{j=1}^d3^j\Bigr)\le r3^{d+1},\qquad
 |\mathbb EP(X)-\mathbb EP(Z)|\le r\delta3^{d+1}.
 \label{prob:jackson-coefficients}
\end{equation}

For \(|y|\ge1\), parity and the identity
\(T_j(|y|)=\cosh(j\,\operatorname{arcosh}|y|)\) give
\(|T_j(y)|\le(2|y|)^j\).
For \(|x|>r\), set \(a=2|x|/r>2\). Since
\(\sum_{j=1}^d a^j\le2a^d\),
\[
 |P(x)|\le r+2r\sum_{j=1}^d a^j\le5ra^d.
\]
As \(|h(x)|\le |x|\le ra^d\), we have
\(|h(x)-P(x)|\le6ra^d\).
Since \(n\) is even,
\(\mathbb E|X|^n+\mathbb E|Z|^n\le2H^n+\delta\).
For \(U=X\) or \(Z\), we have \((|U|/r)^d\le(|U|/r)^n\) on
\(\{|U|>r\}\) since \(d\le n\). Summing the two tail bounds gives
\begin{equation}
 \sum_{U\in\{X,Z\}}
 \mathbb E\bigl[|h(U)-P(U)|\mathbf1_{\{|U|>r\}}\bigr]
 \le6r\,2^d r^{-n}(2H^n+\delta).
 \label{prob:jackson-tails}
\end{equation}
Combining the approximation error \eqref{prob:jackson-approximation}
for each law with the moment error \eqref{prob:jackson-coefficients}
and the tail bound \eqref{prob:jackson-tails} gives
\begin{equation}
 |\mathbb Eh(X)-\mathbb Eh(Z)|
 \le48r/m+r\delta3^{d+1}
       +6r\,2^d r^{-n}(2H^n+\delta).
 \label{prob:jackson-before-absorption}
\end{equation}
The choice \(r=4\max(1,H)\) gives both \(H/r\le1/4\) and \(1/r\le1/4\),
so the factor \(2^d\) in the tail bound is offset by \(4^{-n}\)
in both terms. With \(d=n/2-2\) and \(m=n/4\), we obtain
\[
 48r/m=768Q/n,\qquad
 12r\,2^d4^{-n}\le48Q2^{-n}.
\]
Furthermore, for \(n\ge8\),
\begin{equation}
 3^{d+1}+6\,2^d4^{-n}\le3^{n/2}.
 \label{prob:jackson-absorption}
\end{equation}
Indeed, the first summand is \(3^{n/2}/3\) and the second
is at most one. Substituting \eqref{prob:jackson-absorption} into
\eqref{prob:jackson-before-absorption} and taking the supremum over \(h\)
gives \eqref{prob:jackson-w1}.
\end{proof}

\subsection{Wasserstein bound for simple-geodesic sums}

Fix a universal constant \(C\ge2\) in Theorem~\ref{thm:centered}.
We apply Lemma~\ref{lem:jackson} using this theorem and the Poisson
moment bound in Lemma~\ref{lem:bernstein}.
For \(A,B>0\), \(L\ge2\) and an integer \(n\ge2\), put
\(A_0=\max\{1,2A\}\) and set
\begin{align}
 \Delta_n(g,L;A)
 &=\frac{A_0^n}{g}e^{2nBL}
      [C(n+1)(BL+1)]^{C(n+1)},\label{prob:delta}\\
 H_n&=2\sqrt{Vn}+3bn,\qquad Q_n=\max\{1,H_n\},
 \label{prob:HQ}
\end{align}
with \(V,b\) from \eqref{prob:bernstein-parameters} and the dependence
of \(\Delta_n\) on \(B,C\) suppressed. For fixed \(A,B\),
\[
 Q_n/n
 =\max\{1/n,\,2\sqrt{V/n}+3A/L\}
 =O_{A,B}\!\left(n^{-1/2}+L^{-1}\right).
\]

\begin{proposition}[Uniform Wasserstein bound]
\label{prop:probability}
Let \(n\in4\mathbb N\), \(n\ge8\), and suppose
\begin{equation}
 g\ge[C(n+1)(BL+1)]^C.
 \label{prob:probability-gate}
\end{equation}
Then, uniformly for \(v\in\mathcal W_L(A)\),
\begin{equation}
 W_1(\mathcal L(Z_g(v)),\mathcal L(Z_P(v)))
 \le\frac{768Q_n}{n}+48Q_n2^{-n}
                  +4Q_n3^{n/2}\Delta_n(g,L;A).
 \label{prob:probability-bound}
\end{equation}
\end{proposition}

\begin{proof}
Both first moments vanish by centering. For \(2\le j\le n\),
\eqref{prob:probability-gate} implies \eqref{prob:centered-gate}
with \(m=j\) and \(R=BL\). Apply Theorem~\ref{thm:centered} to
\(j\) copies of \(v\). We have \(\|v\|_\infty^j\le(2A)^j\le A_0^n\),
and both \(e^{2jBL}\) and \([C(j+1)(BL+1)]^{C(j+1)}\) increase with
\(j\). Hence \(\Delta_n(g,L;A)\) bounds the absolute difference of
the \(j\)-th moments. The bound following \eqref{eq:geometric-variables}
gives \(\mathbb E_g|Z_g(v)|^n<\infty\).
Lemma~\ref{lem:bernstein} gives
\(\mathbb E|Z_P(v)|^n\le H_n^n\).
The assertion therefore follows from Lemma~\ref{lem:jackson} with
\(X=Z_g(v)\), \(Z=Z_P(v)\), \(\delta=\Delta_n(g,L;A)\),
and \(H=H_n\).
\end{proof}

There is no additional restriction \(n\le L\).
For fixed \(g,L\), increasing \(n\) within the range
\eqref{prob:probability-gate} decreases \(Q_n/n\) but increases
\(3^{n/2}\Delta_n\) in \eqref{prob:probability-bound}.
Under \eqref{sp:adaptive-gates}, Lemma~\ref{lem:adaptive} gives a
choice of \(n\) for which \(3^{n/2}\Delta_n\le g^{-1/2}\).


\section{The trace formula and the scalar central limit theorem}\label{sp:section}

In Selberg's trace formula the weight \(W=W_{L,\tau}\) of a primitive
geodesic includes all its iterates and can be unbounded near zero.
For simple geodesics we use the truncation \(w=w_{L,\tau}\) in
\eqref{eq:kernel-definition} so that Proposition~\ref{prop:probability}
applies. We bound the cutoff error and the contribution of non-simple
geodesics in \(L^1\). We combine these bounds with a normal approximation for
the compensated Poisson integral and choose the moment order to obtain
the rate \eqref{eq:main-rate} in Theorem~\ref{thm:spectral}.

We use the notation and Fourier convention of Section~\ref{sec:conventions},
with \(\sigma_f\) as in \eqref{eq:spectral-statistic}. Set \(A=32\|F\|_\infty\).
Unless stated otherwise, \(\tau>0\) is fixed and \(L\ge2\).

\subsection{The geodesic weight and its truncation}

In the weight \(W(x)\) of a primitive unoriented geodesic, the prefactor
\(2x/L\) depends on the primitive length \(x\), while the \(k\)th
summand depends on the iterate length \(kx\)
\cite[\S3.1, formula after (3.1)]{RW23}.

\begin{lemma}[Bounds for the geodesic weight]\label{lem:kernel}
Write \(W=P_\tau+T_\tau\), where \(T_\tau\) is the contribution of the
iterates with \(k\ge2\) and the \(k=1\) term is
\[
 P_\tau(x)=\frac{2x}{L}\frac{F(x/L)\cos(\tau x)}{\sinh(x/2)}.
\]
Each entry in the table is an upper bound uniform in \(\tau\in\mathbb R\).
\begin{equation}\label{sp:envelopes}
\begin{array}{c|cc}
 &0<x\le1&x\ge1\\ \hline
 |P_\tau(x)|&A/L&Axe^{-x/2}/L\\
 |T_\tau(x)|&A(1-\log x)/L&Axe^{-x}/L\\
 |W(x)|&A(1-\log x)/L&Axe^{-x/2}/L .
\end{array}
\end{equation}
Consequently \(W,w\in L^p(\nu)\) for every finite \(p\ge1\), with
\(\nu\) as in \eqref{eq:geometric-variables}.
The truncated weight \(w\) belongs to the class \(\mathcal W_L(A)\)
defined in \eqref{eq:envelope-class}.
\end{lemma}

\begin{proof}
Put \(M_F=\|F\|_\infty\). For \(0<x\le1\), let
\(q=\lfloor1/x\rfloor\). After taking absolute values in
\eqref{eq:kernel-definition}, we split the sum at \(q\) and use
\[
 \sum_{k\le q}\frac1{\sinh(kx/2)}
 \le\frac2x(1-\log x),\qquad
 \sum_{k>q}\frac1{\sinh(kx/2)}
 \le\frac8{(1-e^{-1})x}.
\]
For \(k\le q\), use \(\sinh(kx/2)\ge kx/2\) and
\(\sum_{k\le q}1/k\le1+\log q\). For \(k>q\), we have \(kx>1\), so
\(1/\sinh(kx/2)\le2e^{-kx/2}/(1-e^{-1})\). Summing the geometric
series and using \(1-e^{-x/2}\ge x/4\) gives the second bound.
Multiplication by \(2xM_F/L\)
gives the bounds for both \(W\) and \(T_\tau\), since \(4+16/(1-e^{-1})<32\).
The \(k=1\) term satisfies \(|P_\tau|\le4M_F/L\).

For \(x\ge1\), geometric summation gives
\[
 |W(x)|\le
 \frac{4M_Fxe^{-x/2}}{L(1-e^{-1})(1-e^{-1/2})},\qquad
 |T_\tau(x)|\le
 \frac{4M_Fxe^{-x}}{L(1-e^{-2})(1-e^{-1/2})}.
\]
Both numerical coefficients are less than \(32\). Since we took
absolute values term by term, the majorant for \(|W|\) also bounds
\(|P_\tau|\). For the density \(\rho(x)=(\cosh x-1)/x\) we have
\begin{equation}\label{sp:intensity-elementary}
 \rho(x)\le x\quad(0<x\le1),\qquad
 \rho(x)\le\frac{e^x}{2x}\quad(x>0).
\end{equation}
The first bound follows from the power series for \(\cosh x-1\) and the
second from \(\cosh x-1=e^x(1-e^{-x})^2/2\).
Near zero the logarithmic bound in \eqref{sp:envelopes} is integrable
to every finite power against \(x\,dx\). Both weights vanish for \(x>BL\).
Since \(|w|\le |W|\) and \(w\) vanishes for \(x\le e^{-L}\),
\eqref{sp:envelopes} gives \(w\in\mathcal W_L(A)\).
\end{proof}

\subsection{The trace formula and integrability of the spectral statistic}

Write \(h_{L,\tau}(r)=f(L(r-\tau))+f(L(r+\tau))\) for the summand in
\eqref{eq:spectral-statistic}. On \(X\in\mathcal M_g\) we split the
geodesic sum into the
truncated sum over simple geodesics, the cutoff error and the
contribution of non-simple geodesics. In the notation of
Section~\ref{sec:conventions}, these are
\begin{align}
 Y(X)&=\sum_{\gamma\in\mathcal C_{\mathrm{simp}}(X)}
                    w(\ell_\gamma),\nonumber\\
 D^{\rm short}(X)
   &=\sum_{\gamma\in\mathcal C_{\mathrm{simp}}(X)}
          [1-\chi(\ell_\gamma/a_L)]W(\ell_\gamma),\label{sp:remainders}\\
 D^{\rm ns}(X)&=\sum_{\gamma\ {\rm non\text{-}simple}}
                         W(\ell_\gamma).\nonumber
\end{align}
By \eqref{eq:geometric-variables}, \(Y(X_g)=Y_g(w)\).
Since the cutoff depends on the primitive length, it multiplies all
iterates of a given simple geodesic by the same factor.

\begin{proposition}[Geodesic decomposition and integrability]\label{sp:trace}
For every \(g\ge2\) and \(L\ge2\), the variables in
\eqref{sp:remainders} and \(S_{g,L,\tau}\) are real, measurable and
integrable under the normalized Weil--Petersson law. Pointwise,
\begin{equation}\label{sp:trace-identity}
 S_{g,L,\tau}=\mathcal I_{g,L,\tau}+Y+D^{\rm short}+D^{\rm ns},
 \qquad
 \mathcal I_{g,L,\tau}=(g-1)
          \int_{\mathbb R}h_{L,\tau}(r)r\tanh(\pi r)\,dr.
\end{equation}
A bar denotes centering under the Weil--Petersson law. Thus
\begin{equation}\label{sp:centered-trace}
 S_{g,L,\tau}-\mathbb E_gS_{g,L,\tau}
       =\overline Y+\overline D^{\rm short}+\overline D^{\rm ns}.
\end{equation}
Here \(\overline Y=Z_g(w)\). Integrability for every \(g\ge2\) follows
from the bound
\begin{equation}\label{sp:absolute-integrability}
 \mathbb E_g\sum_{\gamma\ {\rm primitive,\ unoriented}} |W(\ell_\gamma)|
 \le\frac A L\left[\frac{3C_s}{4}
                         +205(2g-2)e^{BL}\right],
\end{equation}
where \(C_s\) is the constant of Lemma~\ref{lem:short-intensity}.
\end{proposition}

\begin{proof}
By the Fourier convention \eqref{eq:fourier},
\[
 \widehat h_{L,\tau}(u)=\frac2L F(u/L)\cos(\tau u),
 \qquad \operatorname{supp}\widehat h_{L,\tau}\subset[-BL,BL].
\]
For fixed \(L,\tau,c>0\), integration by parts in the inverse Fourier
formula shows that, for every integer \(N\ge0\),
\[
 \sup_{|y|\le c}|h_{L,\tau}(r+iy)|
        \le C_{f,L,\tau,c,N}(1+|r|)^{-N}.
\]
All boundary terms vanish because the Fourier transform is smooth and
compactly supported. Thus the even entire function \(h_{L,\tau}\) is admissible for
Selberg's trace formula. Weyl's law and the decay estimate give absolute
convergence of the sum over real \(r_j\). Each surface has only finitely
many imaginary spectral parameters. For \(|\eta|\le1/2\), evenness of
\(f\) and \(f(\bar z)=\overline{f(z)}\) give
\(h_{L,\tau}(i\eta)=2\operatorname{Re}f(L\tau+iL\eta)\).
The zero eigenvalue contributes the deterministic term
\(h_{L,\tau}(i/2)\), which cancels upon centering.

With \(h=h_{L,\tau}\) and the sum taken over oriented primitive geodesics,
Selberg's trace formula \cite[\S3]{R23} reads
\[
 \sum_j h(r_j)=\frac{\operatorname{area}(X)}{4\pi}
       \int_{\mathbb R}h(r)r\tanh(\pi r)\,dr
 +\sum_{\gamma\ {\rm primitive,\ oriented}}\sum_{k\ge1}
       \frac{\ell_\gamma\widehat h(k\ell_\gamma)}
                            {2\sinh(k\ell_\gamma/2)} .
\]
Gauss--Bonnet gives \(\operatorname{area}(X)/(4\pi)=g-1\).
After substituting \(\widehat h\), we pair the two orientations to obtain
the weight \(W\) in \eqref{eq:kernel-definition}. For simple geodesics,
write \(W(x)=w(x)+[1-\chi(x/a_L)]W(x)\). Summing as in
\eqref{sp:remainders} gives \eqref{sp:trace-identity}.

On Teichm\"uller space the sums in \eqref{sp:remainders} and the sum
of absolute values in \eqref{sp:absolute-integrability} are Borel
functions of the marked lengths. They are invariant under the mapping
class group and descend to Borel functions on moduli space through
local finite quotient charts.

We next prove integrability for every genus.
Every non-simple primitive geodesic has length at least
\begin{equation}\label{sp:length-gap}
 a=4\operatorname{arsinh}(1)>2;
\end{equation}
see \cite[Lemma~6.1(i)]{R23}. Hence all primitive geodesics of length
at most one are simple. Lemmas~\ref{lem:short-intensity} and \ref{lem:kernel} imply
\[
 \mathbb E_g\sum_{\ell_\gamma\le1}|W(\ell_\gamma)|
 \le\frac{C_sA}{L}\int_0^1x(1-\log x)\,dx
 =\frac{3C_sA}{4L}.
\]
For the remaining lengths use the deterministic bound
\cite[Lemma~2.2, (2.1)]{AMI}
\[
 \#\{\gamma\ {\rm primitive,\ oriented}:\ell_\gamma\le R\}
           \le205(2g-2)e^R .
\]
It also bounds the unoriented count. Since \(xe^{-x/2}\le2/e<1\)
and \(W=0\) for \(x>BL\), the contribution from lengths greater than
one is at most \(205A(2g-2)e^{BL}/L\) on each surface.
This proves \eqref{sp:absolute-integrability}.
Each of \(|Y|\), \(|D^{\rm short}|\) and \(|D^{\rm ns}|\) is bounded by
\(\sum_\gamma |W(\ell_\gamma)|\).
By \eqref{sp:trace-identity} and \eqref{sp:absolute-integrability},
\(S_{g,L,\tau}\) is measurable and integrable, without any need to
integrate its spectral series term by term. Subtracting expectations
in \eqref{sp:trace-identity} gives \eqref{sp:centered-trace}.
\end{proof}

\subsection{Poisson variance and normal approximation}

With the Poisson measure \(\Pi\) of \eqref{eq:geometric-variables}, set
\[
 Z_L=Z_P(w_{L,\tau}),\qquad
 Z_L^{\rm full}=\int W_{L,\tau}(d\Pi-d\nu).
\]
For \(Z_L^{\rm full}\) the \(k=1\) term gives the leading contribution
to the variance. We estimate the higher iterates and then the change
in variance caused by truncation. The comparison with the surface
statistic uses \(Z_L\) normalized by \(\sigma_f\), so the normal
approximation includes the error
\(\lvert\operatorname{Var}Z_L-\sigma_f^2\rvert/\sigma_f^2\).
Define
\begin{equation}\label{sp:variance-constants}
 h_F(u)=uF(u)^2\ (u\ge0),\qquad
 D_F=F(0)^2+\int_0^\infty|h_F''(u)|\,du,\qquad
 K_{f,\tau}=\frac{D_F}{\tau^2}+\frac{29}{4}A^2.
\end{equation}
Recall \(I_k=\int_0^1x(1-\log x)^k\,dx\) from the proof of
Lemma~\ref{lem:bernstein}.

\begin{proposition}\label{sp:poisson}
For \(L\ge2\),
\begin{align}
 |\operatorname{Var}Z_L^{\rm full}-\sigma_f^2|
       &\le K_{f,\tau}L^{-2},\nonumber\\
 |\operatorname{Var}Z_L-\sigma_f^2|
       &\le K_{f,\tau}L^{-2}+\frac{25}{4}A^2e^{-2L},\label{sp:variance}\\
 \int|w|^3\,d\nu\le\int|W|^3\,d\nu
       &\le\frac{83A^3}{8L^3}.\label{sp:third}
\end{align}
Consequently
\begin{equation}\label{sp:poisson-normal}
 W_1\bigl(\mathcal L(Z_L/\sigma_f),N(0,1)\bigr)
 \le \frac{K_{f,\tau}}{\sigma_f^2L^2}
       +\frac{25A^2}{4\sigma_f^2}e^{-2L}
       +\frac{83A^3}{8\sigma_f^3L^3}.
\end{equation}
For the mixed moments in Proposition~\ref{prop:fdd}, we also record
the following bound for every integer \(k\ge3\).
\begin{equation}\label{sp:higher}
 \int|w|^k\,d\nu\le\int|W|^k\,d\nu
 \le\frac{A^k}{L^k}
     \left[I_k+\frac{\Gamma(k)}{2(k/2-1)^k}\right].
\end{equation}
\end{proposition}

\begin{proof}
By Lemma~\ref{lem:kernel}, both weights belong to
\(L^1(\nu)\cap L^2(\nu)\). The Poisson isometry
\cite[Lemma~12.2]{LP17} gives
\(\operatorname{Var} Z_L^{\rm full}=\int W^2\,d\nu\) and
\(\operatorname{Var} Z_L=\int w^2\,d\nu\).
The hyperbolic factors in \(P_\tau(x)^2\rho(x)\) cancel:
\[
 P_\tau(x)^2\rho(x)
       =\frac{8x}{L^2}F(x/L)^2\cos^2(\tau x).
\]
With \(x=Lu\) and \(2\cos^2t=1+\cos(2t)\), we obtain
\begin{equation}\label{sp:principal-variance}
 \int P_\tau^2\,d\nu=\sigma_f^2
              +4\int_0^\infty h_F(u)\cos(2\tau Lu)\,du.
\end{equation}
For \(\xi>0\), two integrations by parts give
\[
 \int_0^\infty h_F(u)\cos(\xi u)\,du
   =-\frac{h_F'(0)}{\xi^2}
       -\frac1{\xi^2}\int_0^\infty h_F''(u)\cos(\xi u)\,du.
\]
Here \(h_F(0)=0\) and \(h_F'(0)=F(0)^2\). The boundary terms at infinity
vanish since \(F\) has compact support. Taking \(\xi=2\tau L\) bounds
the error in \eqref{sp:principal-variance} by \(D_F/(\tau^2L^2)\).

We estimate \(\int |P_\tau T_\tau|\,d\nu\) directly to obtain a bound
of order \(L^{-2}\). Applying Cauchy--Schwarz to the separate
\(L^2(\nu)\) bounds would give only \(O(L^{-1})\).
Using \(|W^2-P_\tau^2|\le2|P_\tau T_\tau|+T_\tau^2\), we bound the
contribution of \((0,1]\) to \(\int |W^2-P_\tau^2|\,d\nu\) by
\[
 \frac{A^2}{L^2}
 \int_0^1x\{2(1-\log x)+(1-\log x)^2\}\,dx
 =\frac{11A^2}{4L^2}.
\]
The contribution from \((1,\infty)\) is at most
\[
 \frac{A^2}{L^2}
 \left\{\int_1^\infty xe^{-x/2}\,dx+
                      \frac12\int_1^\infty xe^{-x}\,dx\right\}
 \le\frac{9A^2}{2L^2}.
\]
The total is at most \(29A^2/(4L^2)\). Together with
\eqref{sp:principal-variance} and the bound on its oscillatory term,
this proves the estimate for \(\operatorname{Var}Z_L^{\rm full}\).

Along with the change in variance we estimate \(\int |W-w|\,d\nu\).
The same calculation with \(C_s x\,dx\) in place of \(d\nu\) will
bound the cutoff error for simple geodesics in the proof of
Proposition~\ref{prop:restoration}.
Put \(\eta_L=2e^{-L}<1\) and \(s_L=1-\log\eta_L=L+1-\log2\).
Since \(0\le\chi\le1\) and \(w=W\) for \(x\ge\eta_L\), only
\((0,\eta_L)\) contributes to the following integrals. Using
\eqref{sp:envelopes} and \(\rho(x)\le x\) on this interval gives
\begin{equation}\label{sp:cutoff-integrals}
\begin{split}
 \int|W-w|\,d\nu
  &\le\frac{A\eta_L^2}{L}\left(\frac{s_L}{2}+\frac14\right)
        \le3Ae^{-2L},\\
 0\le\int(W^2-w^2)\,d\nu
  &\le\frac{A^2\eta_L^2}{L^2}
       \left(\frac{s_L^2}{2}+\frac{s_L}{2}+\frac14\right)
        \le\frac{25}{4}A^2e^{-2L}.
\end{split}
\end{equation}
Indeed \(s_L\le L+1/2\) gives \((2s_L+1)/L\le3\).
For the second estimate use
\(s_L/L\le3/2\), \(s_L/L^2\le3/4\), and
\(1/(4L^2)\le1/16\). The second bound in \eqref{sp:cutoff-integrals}
and the full variance estimate give \eqref{sp:variance}.

For \(k\ge3\), the contribution to \(\int |W|^k\,d\nu\) from
\((0,1]\) is at most \(A^k I_k/L^k\). On \((1,\infty)\),
\eqref{sp:envelopes} and \eqref{sp:intensity-elementary} give the upper bound
\[
 \frac{A^k}{2L^k}\int_0^\infty
              x^{k-1}e^{-(k/2-1)x}\,dx.
\]
Evaluating the gamma integral proves \eqref{sp:higher}.
For \(k=3\), the recurrence in the proof of Lemma~\ref{lem:bernstein}
gives \(I_3=19/8\) and the gamma term is \(8\). Their sum \(83/8\)
yields \eqref{sp:third}.

For real \(v\in L^1(\nu)\cap L^3(\nu)\) and \(\sigma>0\), we use the bound
\begin{equation}\label{sp:stein}
 W_1\left(\mathcal L\left(\frac{\int v(d\Pi-d\nu)}{\sigma}\right),
                    N(0,1)\right)
 \le \left|1-\frac{\int v^2\,d\nu}{\sigma^2}\right|
                  +\frac{\int|v|^3\,d\nu}{\sigma^3}.
\end{equation}
Put \(u=v/\sigma\) and \(U=\int u(d\Pi-d\nu)\). By interpolation
\(u\in L^2(\nu)\), so \(U\) is centered and square integrable.
By \cite[Corollary~3.7]{LP17}, we may realize \(\Pi\) as a proper
Poisson process, that is, a countable sum of random point masses,
without changing its law. The add-one difference \(D_xU=u(x)\) is
deterministic, so
\[
 \int\mathbb E|D_xU|^2\,d\nu(x)=\int u^2\,d\nu<\infty.
\]
The operator \(\mathcal P_t\) in \cite[(20.5)]{LP17} preserves constants,
so \(\mathcal P_t D_xU=u(x)\). The two terms in
\cite[Theorem~21.2, (21.4)]{LP17} therefore reduce to
\(\lvert 1-\int u^2\,d\nu\rvert\) and \(\int |u|^3\,d\nu\),
which gives \eqref{sp:stein}.
Taking \(v=w\) and \(\sigma=\sigma_f\) proves \eqref{sp:poisson-normal}
without a lower bound on \(\operatorname{Var}Z_L\).
\end{proof}

\subsection{Bounds for the two remainders}

In \eqref{sp:centered-trace}, the cutoff error comes from simple
geodesics of length less than \(2e^{-L}\). For non-simple geodesics
we combine the decay of \(W\) with Lemma~\ref{sp:nonsimple-count}.
Recall from \eqref{sp:nonsimple-cumulative}
that \(N_g^{\rm ns}(t)=\mu_g^{\rm ns}((0,t])\) is the expected number
of non-simple geodesics of length at most \(t\). By \eqref{sp:length-gap},
\(\mu_g^{\rm ns}\) is supported on \([a,\infty)\).

\Needspace{19\baselineskip}
\begin{proposition}[Cutoff error and non-simple geodesics]\label{prop:restoration}
Fix \(K,\epsilon>0\). Under
\begin{equation}\label{sp:restoration-gates}
 g\ge g_0(K,\epsilon),\qquad L\ge2,\qquad BL\le K\log g,
\end{equation}
the expected sum of the absolute weights over non-simple geodesics
satisfies the following bound uniformly in \(\tau\in\mathbb R\).
\begin{equation}\label{sp:nonsimple-weighted}
\begin{split}
 \mathcal M_{\rm ns}
  &:=\mathbb E_g\sum_{\gamma\ {\rm non\text{-}simple,\ primitive,\ unoriented}}
                             |W_{L,\tau}(\ell_\gamma)|\\
  &\le\frac{C_{K,\epsilon}A}{gL}\,BL
            \left(1+\frac1{1+2\epsilon}\right)
                   e^{(1/2+\epsilon)BL}
   \le\frac{2C_{K,\epsilon}AB}{g}e^{(1/2+\epsilon)BL}.
\end{split}
\end{equation}
If \(BL<a\), then \(\mathcal M_{\rm ns}=0\). For \(\tau>0\), we also have
\begin{equation}\label{sp:restoration}
\begin{split}
 W_1\left(\mathcal L(\mathsf X_{g,L,\tau}),
              \mathcal L\left(\frac{\overline Y}{\sigma_f}\right)\right)
 \le \frac{6C_sA}{\sigma_f}e^{-2L}
       +\frac{4C_{K,\epsilon}AB}{\sigma_f g}
                       e^{(1/2+\epsilon)BL}.
\end{split}
\end{equation}
\end{proposition}

\begin{proof}
Put \(R=BL\). If \(R<a\), then \eqref{sp:length-gap} and the support
of \(W\) give \(\mathcal M_{\rm ns}=0\). For \(R\ge a\), set
\(\phi(x)=xe^{-x/2}\). By Lemma~\ref{lem:kernel},
\[
 \mathcal M_{\rm ns}\le\frac A L\int_{[a,R]}\phi\,d\mu_g^{\rm ns}.
\]
Since \(a>2\), \(\phi\) decreases on \([a,\infty)\). Integrating
\(\phi(x)=\phi(R)+\int_x^R(t/2-1)e^{-t/2}\,dt\) against
\(\mu_g^{\rm ns}\) and applying Tonelli's theorem, we obtain
\begin{equation}\label{sp:stieltjes}
 \int_{[a,R]}\phi\,d\mu_g^{\rm ns}
  =\phi(R)N_g^{\rm ns}(R)
       +\int_a^R(t/2-1)e^{-t/2}N_g^{\rm ns}(t)\,dt.
\end{equation}
Since \(a\le t\le R=BL\le K\log g\), Lemma~\ref{sp:nonsimple-count}
applies throughout the integral and \(0\le t/2-1\le R/2\).
With \(\alpha=1/2+\epsilon\), we obtain
\[
 \int_{[a,R]}\phi\,d\mu_g^{\rm ns}
 \le\frac{C_{K,\epsilon}}g
       \left[Re^{\alpha R}+\frac R2\int_a^R e^{\alpha t}\,dt\right]
 \le\frac{C_{K,\epsilon}}g
                R\left(1+\frac1{2\alpha}\right)e^{\alpha R}.
\]
This proves \eqref{sp:nonsimple-weighted}.

Lemma~\ref{lem:short-intensity} and \eqref{sp:envelopes}
give, with \(\eta_L=2e^{-L}<1\),
\[
 \mathbb E_g|D^{\rm short}|
 \le\frac{C_sA}{L}\int_0^{\eta_L}x(1-\log x)\,dx
 \le3C_sAe^{-2L}.
\]
The last step uses the calculation in \eqref{sp:cutoff-integrals}.
Also \(\mathbb E_g|D^{\rm ns}|\le\mathcal M_{\rm ns}\).
Evaluate \(\mathsf X_{g,L,\tau}\) and \(\overline Y/\sigma_f\) on the
same random surface \(X_g\). By \eqref{sp:centered-trace}, the left-hand
side of \eqref{sp:restoration} is at most
\[
 \frac1{\sigma_f}\mathbb E_g\bigl(
       |\overline D^{\rm short}|+|\overline D^{\rm ns}|\bigr).
\]
Since \(\mathbb E_g|\overline D|\le2\mathbb E_g|D|\), the short-curve
estimate and \eqref{sp:nonsimple-weighted} give \eqref{sp:restoration}.
\end{proof}

\subsection{The finite-genus spectral bound}\label{sp:scalar-section}

Let \(C\ge2\) be the same universal constant as in
\eqref{prob:delta}--\eqref{prob:probability-bound}, and let
\(\mathcal E(g,L,n)\) denote the right-hand side of
\eqref{prob:probability-bound}. We use \(A_0=\max\{1,2A\}\),
\(V,b\) from \eqref{prob:bernstein-parameters} and
\(\Delta_n,H_n,Q_n\) from \eqref{prob:delta}--\eqref{prob:HQ}.
In the following bound only the comparison between the simple-geodesic
sum and the Poisson integral depends on the moment order \(n\).

\begin{proposition}\label{prop:finite-genus}
Fix \(K,\epsilon>0\). Suppose
\begin{equation}\label{sp:finite-genus-gates}
\begin{gathered}
 L\ge2,\qquad n\in4\mathbb N,\quad n\ge8,\qquad
 g\ge[C(n+1)(BL+1)]^C,\\
 g\ge g_0(K,\epsilon),\qquad BL\le K\log g .
\end{gathered}
\end{equation}
Then
\begin{equation}\label{sp:finite-genus-bound}
\begin{split}
 W_1\bigl(\mathcal L(\mathsf X_{g,L,\tau}),N(0,1)\bigr)
 \le{}&\frac{\mathcal E(g,L,n)}{\sigma_f}
       +\frac{K_{f,\tau}}{\sigma_f^2L^2}
       +\frac{83A^3}{8\sigma_f^3L^3}\\
 &+\left(\frac{25A^2}{4\sigma_f^2}
                     +\frac{6C_sA}{\sigma_f}\right)e^{-2L}
       +\frac{4C_{K,\epsilon}AB}{\sigma_f g}
                          e^{(1/2+\epsilon)BL}.
\end{split}
\end{equation}
\end{proposition}

\begin{proof}
By Lemma~\ref{lem:kernel}, \(w_{L,\tau}\in\mathcal W_L(A)\).
Proposition~\ref{prop:probability} and homogeneity of \(W_1\) give
\[
 W_1\bigl(\mathcal L(\overline Y/\sigma_f),\mathcal L(Z_L/\sigma_f)\bigr)
       \le\frac{\mathcal E(g,L,n)}{\sigma_f}.
\]
Combining this bound with \eqref{sp:restoration} and
\eqref{sp:poisson-normal} by the triangle inequality proves
\eqref{sp:finite-genus-bound}.
\end{proof}

A numerical genus threshold in \eqref{sp:finite-genus-gates} would
require values for the constant $C$ in Theorem~\ref{thm:centered}
and for $g_0(K,\epsilon)$ in Lemma~\ref{sp:nonsimple-count}.

\subsection{Choice of the moment order}

Write \(t=\log g\) and set
\begin{equation}\label{sp:adaptive-H}
 \Lambda(t)=\log[4C(t+1)^2],\qquad
 D=D(t,L)=1+\log A_0+2BL+\frac12\log3+2C\Lambda(t).
\end{equation}
To ensure \(3^{n/2}\Delta_n\le e^{-t/2}\) under the hypotheses below,
we choose the largest multiple of four not exceeding \(t/(2D)\).

\begin{lemma}\label{lem:adaptive}
If
\begin{equation}\label{sp:adaptive-gates}
 L\ge2,\qquad g\ge g_0(1,1/2),\qquad t\ge16D(t,L),
\end{equation}
then
\begin{equation}\label{sp:adaptive-order}
 n=4\left\lfloor\frac{t}{8D(t,L)}\right\rfloor
\end{equation}
satisfies every condition of Proposition~\ref{prop:finite-genus} with
\(K=1\) and \(\epsilon=1/2\). Moreover
\begin{equation}\label{sp:adaptive-error}
 3^{n/2}\Delta_n\le e^{-t/2},\qquad
 \mathcal E(g,L,n)\le820\left[
             \frac{4D}{t}+4\sqrt{\frac{VD}{t}}+\frac{3A}{L}\right].
\end{equation}
\end{lemma}

\begin{proof}
By \eqref{sp:adaptive-H}--\eqref{sp:adaptive-order}, we have
\(t/(8D)\ge2\) and \(D\ge2BL\), so
\begin{equation}\label{sp:adaptive-order-bounds}
 8\le n\le\frac{t}{2D},\qquad
 n\ge\frac{t}{2D}-4\ge\frac{t}{4D},\qquad
 BL\le\frac D2\le\frac{t}{32}.
\end{equation}
In particular \(n\le t\) and \(BL\le t\).
Let \(P_*=C(n+1)(BL+1)\). Then
\(\log P_*\le\Lambda(t)\) and \(n+1\le2n\), so
\[
\begin{split}
 \log(3^{n/2}\Delta_n)
 &=-t+n(\log A_0+2BL+\tfrac12\log3)
                       +C(n+1)\log P_*\\
 &\le-t+n(D-1)\le-t/2.
\end{split}
\]
Since \(C\log P_*\le C\Lambda(t)\le D/2\le t/32<t\), we have
\(g\ge P_*^C\). The remaining conditions in \eqref{sp:finite-genus-gates}
follow from \eqref{sp:adaptive-gates}, \eqref{sp:adaptive-order} and
\eqref{sp:adaptive-order-bounds}.

We have \(n2^{-n}\le1\) and \(ne^{-t/2}\le te^{-t/2}\le2/e<1\).
Substituting these bounds and the first inequality of
\eqref{sp:adaptive-error} into \eqref{prob:probability-bound} gives
\[
 \mathcal E(g,L,n)\le(768+48+4)\frac{Q_n}{n}=\frac{820Q_n}{n}.
\]
Finally
\[
 \frac{Q_n}{n}
 \le\frac1n+2\sqrt{\frac Vn}+\frac{3A}{L}
 \le\frac{4D}{t}+4\sqrt{\frac{VD}{t}}+\frac{3A}{L},
\]
which proves the remaining assertion.
\end{proof}

\begin{proof}[Proof of Theorem~\ref{thm:spectral}]
Suppose \eqref{sp:adaptive-gates} holds. Apply
Proposition~\ref{prop:finite-genus} with \(K=1\), \(\epsilon=1/2\)
and the order \(n\) supplied by Lemma~\ref{lem:adaptive}.
For fixed \(f,B\),
\[
 V\le A^2(5/16+B^2/4),\qquad
 D(t,L)\le C_{f,B}[L+\log(t+2)],\qquad D/t\le1/16.
\]
It follows from \eqref{sp:adaptive-error} that
\(\mathcal E(g,L,n)=O_{f,B}(\sqrt{D/t}+L^{-1})\).
The remaining terms in \eqref{sp:finite-genus-bound} are
\(O_{f,\tau,B}(L^{-1})\). Indeed, \(BL\le t/32\) gives
\(g^{-1}e^{BL}\le e^{-31t/32}\) and \(L\le t/(32B)\).
The bound on \(D(t,L)\) gives
\[
 \sqrt{\frac Dt}
 \ll_{f,B} \sqrt{\frac Lt}+\sqrt{\frac{\log(t+2)}{t}}.
\]
Since \(\log(t+2)=O(t^{1/3})\), the last term is \(O(t^{-1/3})\).
For \(L\le t^{1/3}\) we have \(t^{-1/3}\le L^{-1}\), and for
\(L>t^{1/3}\) we have \(t^{-1/3}\le\sqrt{L/t}\).
This proves \eqref{eq:main-rate} under condition \eqref{sp:adaptive-gates}.

Let \(L=L(g)\) be a deterministic sequence with \(L\to\infty\) and
\(L=o(\log g)\). Then \(D(\log g,L)=o(\log g)\), so \eqref{sp:adaptive-gates}
holds eventually. The right-hand side of \eqref{eq:main-rate} tends to
zero, proving convergence in \(W_1\) and hence weak convergence.
\end{proof}

At \(L=t^{1/3}\), \eqref{sp:adaptive-H} and \eqref{sp:adaptive-order}
give \(D\asymp_{f,B}t^{1/3}\) and \(n\asymp_{f,B}t^{2/3}\).
Since \(n/L\to\infty\), this choice relies on
Proposition~\ref{prop:probability} allowing \(n>L\).


\section{Joint laws and the local spectral process}\label{sec:process}

As in Theorem~\ref{thm:process}, let \(\tau_b=\tau_0+b/L\) for
\(b\in I=[-M,M]\). For these local frequencies we assume
\begin{equation}\label{proc:positive}
 L\ge \max(2,2M/\tau_0).
\end{equation}
Thus \(\tau_b\ge\tau_0/2\). With \(A=32\|F\|_\infty\) and \(\sigma_f\)
as in \eqref{eq:spectral-statistic}, write \(W_b=W_{L,\tau_b}\) and \(w_b=w_{L,\tau_b}\)
for the geodesic weight and its truncation. By \eqref{eq:kernel-definition},
\begin{align}
 W_b(x)&=\frac{2x}{L}\sum_{k\ge1}
 \frac{F(kx/L)\cos(k\tau_0x+bkx/L)}{\sinh(kx/2)},&
 w_b(x)&=\chi(x/a_L)W_b(x).\label{proc:weights}
\end{align}
In the notation of \eqref{eq:spectral-statistic} and \eqref{eq:geometric-variables},
\begin{equation}\label{proc:processes}
 \mathsf X_{g,L}(b)=\mathsf X_{g,L,\tau_b},\qquad
 \mathsf Y_{g,L}(b)=\frac{Z_g(w_b)}{\sigma_f},\qquad
 \mathsf Z_L(b)=\frac{Z_P(w_b)}{\sigma_f}.
\end{equation}
For all shifts \(b\) we use the same surface for \(\mathsf X_{g,L}\)
and \(\mathsf Y_{g,L}\) and the same Poisson measure for \(\mathsf Z_L\).
The estimate \eqref{sp:restoration} compares the laws at each frequency
separately. To control the expected supremum of
\(|\mathsf X_{g,L}-\mathsf Y_{g,L}|\), we bound the remainders in
\eqref{sp:centered-trace} uniformly in \(b\) before taking expectations.
On a fixed grid we use Theorem~\ref{thm:centered} to compare the joint
moments of \(\mathsf Y_{g,L}\) with those of \(\mathsf Z_L\) at each fixed order.
Derivative bounds then control the error of linear interpolation
between grid points.

\subsection{Derivatives with respect to the shift and a uniform error bound}

Let \(e_L\) denote the envelope before imposing the lower cutoff in
\eqref{eq:envelope-class}. Thus
\begin{equation}\label{proc:envelopes}
 e_L(x)=\frac{\mathbf1_{\{0<x\le BL\}}}{L}
 \begin{cases}1-\log x,&0<x\le1,\\ xe^{-x/2},&x>1,\end{cases}
 \qquad A_L(x)=\mathbf1_{\{x\ge e^{-L}\}}e_L(x).
\end{equation}
For \(F(kx/L)\ne0\), differentiating the cosine in \eqref{proc:weights}
\(j\) times in \(b\) contributes a factor \((kx/L)^j\le B^j\) and
replaces the cosine by a sine or cosine up to sign. Taking absolute
values term by term as in the proof of Lemma~\ref{lem:kernel} gives,
for every integer \(j\ge0\),
\begin{equation}\label{proc:derivatives}
 \sup_{b\in I}|\partial_b^jW_b(x)|\le AB^je_L(x),\qquad
 \sup_{b\in I}|\partial_b^jw_b(x)|\le AB^jA_L(x),\qquad
 \|A_L\|_\infty\le\frac32 .
\end{equation}
Write \(w_c^{(j)}(x)=\left.\partial_b^jw_b(x)\right|_{b=c}\).
For finitely many \(b_i\in I\), integers \(j_i\ge0\) and real
\(\theta_i\), we obtain
\begin{equation}\label{proc:budget}
 \left|\sum_i\theta_i w_{b_i}^{(j_i)}(x)\right|
 \le A\left(\sum_i|\theta_i|B^{j_i}\right)A_L(x).
\end{equation}

To center the paths and their derivatives, we need integrable bounds
for fixed \(g,L\). Put \(U_{g,L}=\sum_{\gamma\ {\rm primitive}}e_L(\ell_\gamma)\).
As in the proof of \eqref{sp:absolute-integrability},
Lemma~\ref{lem:short-intensity} for \(x\le1\) and
\(xe^{-x/2}\le2/e\) for \(x>1\) give
\begin{equation}\label{proc:majorant}
 \mathbb E_g U_{g,L}\le
 \frac1L\left\{\frac{3C_s}{4}
 +\frac2e\,205(2g-2)e^{BL}\right\}<\infty .
\end{equation}
For the Poisson measure, \eqref{sp:intensity-elementary} gives
\begin{equation}\label{proc:poisson-majorant}
 \mathbb E\int e_L\,d\Pi=\int e_L\,d\nu\le L^{-1}e^{BL/2}.
\end{equation}
Indeed, in \(L\int e_L\,d\nu\) the contribution from \(x\le1\) is at most
\(\int_0^1 x(1-\log x)\,dx=3/4\). If \(BL>1\), the remaining contribution
is at most \(\tfrac12\int_1^{BL}e^{x/2}\,dx=e^{BL/2}-e^{1/2}\).

For each integer \(J\ge0\), put \(B_+=\max(1,B)\) and
\(\|u\|_{C^J(I)}=\max_{0\le j\le J}\sup_I|u^{(j)}|\).
By \eqref{proc:derivatives}, each sum in \eqref{sp:remainders}, viewed
as a function of \(b\), has \(C^J(I)\) norm at most \(AB_+^JU_{g,L}\).
For \(\int w_b\,d\Pi\) the corresponding bound is
\(AB_+^J\int e_L\,d\Pi\). Only finitely many curves contribute on each
surface, and only finitely many Poisson atoms contribute almost surely.
The paths are therefore smooth. At each shift, derivative evaluations
are measurable as limits of successive difference quotients. Evaluations
through order \(J\) on a countable dense subset of \(I\) generate the
Borel \(\sigma\)-algebra of \(C^J(I)\), so the paths are measurable
as \(C^J(I)\)-valued random elements.

By separability and \eqref{proc:majorant}--\eqref{proc:poisson-majorant},
the paths have Bochner expectations in \(C^J(I)\). For \(j\le J\)
and \(b\in I\), the bounded linear functional \(u\mapsto u^{(j)}(b)\)
commutes with expectation. Since \(J\) is arbitrary, we may differentiate
under the expectation at every order. Thus \eqref{sp:centered-trace}
identifies \(\mathsf X_{g,L}\) in \(C^J(I)\) with the centered sum
of \(W_b/\sigma_f\) over all primitive geodesics.

\begin{lemma}[Uniform bound for the cutoff error and the non-simple contribution]\label{proc:restoration}
Fix \(K,\epsilon>0\), assume \eqref{sp:restoration-gates} and
denote the right-hand side of \eqref{sp:restoration} by
\begin{equation}\label{proc:restoration-error}
 \mathcal R(g,L)=\frac1{\sigma_f}
 \left\{6C_sAe^{-2L}
 +\frac{4C_{K,\epsilon}AB}{g}e^{(1/2+\epsilon)BL}\right\}.
\end{equation}
For every fixed integer \(J\ge0\),
\begin{equation}\label{proc:CJ-restoration}
 \mathbb E_g\|\mathsf X_{g,L}-\mathsf Y_{g,L}\|_{C^J(I)}
 \le B_+^J\mathcal R(g,L).
\end{equation}
In particular this expectation tends to zero if
\(L\to\infty\) and \(L=o(\log g)\).
\end{lemma}

\begin{proof}
The uncentered error terms are \(D^{\rm short}\) and \(D^{\rm ns}\)
from \eqref{sp:remainders} evaluated at \(\tau_b\).
Their \(C^J\) norms are bounded, respectively, by
\[
 \frac{AB_+^J}{L}
 \sum_{\substack{\gamma\ {\rm simple}\\\ell_\gamma\le2e^{-L}}}
 (1-\log\ell_\gamma),\qquad
 \frac{AB_+^J}{L}
 \sum_{\substack{\gamma\ {\rm non\text{-}simple}\\\ell_\gamma\le BL}}
 \ell_\gamma e^{-\ell_\gamma/2}.
\]
For \(J=0\) these majorants apply uniformly at every positive frequency.
Lemma~\ref{lem:short-intensity} and the calculation in
\eqref{sp:cutoff-integrals} bound the expectation of the first expression
by \(3C_sAB_+^Je^{-2L}\). If \(BL<a\), the second sum is empty by
\eqref{sp:length-gap}. For \(BL\ge a\),
\eqref{sp:stieltjes} and the estimate following it in
Proposition~\ref{prop:restoration} bound the second expectation by
\(2C_{K,\epsilon}ABB_+^Jg^{-1}e^{(1/2+\epsilon)BL}\).
For an integrable Banach-valued random variable \(V\),
\(\mathbb E\|V-\mathbb EV\|\le2\mathbb E\|V\|\).
Applying this inequality to both contributions in \eqref{sp:centered-trace}
and dividing by \(\sigma_f\) proves \eqref{proc:CJ-restoration}.
If \(L\to\infty\) and \(L=o(\log g)\), then for any fixed
\(K,\epsilon>0\), \eqref{sp:restoration-gates} holds eventually and
\(g^{-1}e^{(1/2+\epsilon)BL}=g^{-1+o(1)}\).
Thus \(\mathcal R(g,L)\to0\).
\end{proof}

\subsection{Poisson covariance at local and fixed frequencies}

The scaled difference \(L(\tau-\eta)\) stays bounded for local
frequencies and diverges in absolute value for distinct fixed
frequencies. For real \(\tau,\eta,\xi\), set
\[
 C_L(\tau,\eta)=\frac1{\sigma_f^2}
 \int w_{L,\tau}w_{L,\eta}\,d\nu,\qquad
 H(\xi)=\int_0^\infty h_F(u)\cos(\xi u)\,du,
\]
where \(h_F,D_F\) are as in \eqref{sp:variance-constants}.
For \(b,c\in I\), the weights \(w_b,w_c\) are bounded and supported
in \((0,BL]\) by Lemma~\ref{lem:kernel}, so \eqref{prob:poisson-moments}
gives \(\operatorname{Cov}(\mathsf Z_L(b),\mathsf Z_L(c))=C_L(\tau_b,\tau_c)\).
Define
\[
 \eta_L^{\rm cov}
 =\frac{29A^2}{4\sigma_f^2L^2}
 +\frac{25A^2}{4\sigma_f^2}e^{-2L}.
\]

\begin{lemma}\label{proc:covariance}
For all real \(\tau,\eta\) and \(L\ge2\),
\begin{equation}\label{proc:all-frequency}
 \left|C_L(\tau,\eta)
 -\frac4{\sigma_f^2}
 \{H(L(\tau-\eta))+H(L(\tau+\eta))\}\right|
 \le\eta_L^{\rm cov}.
\end{equation}
Consequently, under \eqref{proc:positive},
\begin{equation}\label{proc:local-covariance}
 \sup_{b,c\in I}
 |C_L(\tau_b,\tau_c)-K_f(b,c)|
 \le\delta_L:=\eta_L^{\rm cov}+\frac{4D_F}{\sigma_f^2\tau_0^2L^2},
\end{equation}
where \(K_f(b,c)=4H(b-c)/\sigma_f^2\) by \eqref{eq:main-covariance}.
For fixed distinct positive \(\tau,\eta\), \(C_L(\tau,\eta)\to0\).
\end{lemma}

\begin{proof}
Write \(W_{L,\tau}=P_\tau+T_\tau\) as in Lemma~\ref{lem:kernel}. Then
\[
 W_{L,\tau}W_{L,\eta}-P_\tau P_\eta
 =P_\tau T_\eta+T_\tau P_\eta+T_\tau T_\eta.
\]
By \eqref{sp:envelopes}, the two mixed terms satisfy the same bounds as
\(P_\tau T_\tau\) in the proof of Proposition~\ref{sp:poisson}, and the
last term satisfies the same bound as \(T_\tau^2\).
For the cutoff error, multiply
\(2|W_{L,\tau}W_{L,\eta}|\le W_{L,\tau}^2+W_{L,\eta}^2\)
by \(1-\chi(x/a_L)^2\) and apply \eqref{sp:cutoff-integrals} at each
frequency. We obtain
\[
\begin{split}
 \int|W_{L,\tau}W_{L,\eta}-P_\tau P_\eta|\,d\nu
 &\le\frac{29A^2}{4L^2},\\
 \int|w_{L,\tau}w_{L,\eta}-W_{L,\tau}W_{L,\eta}|\,d\nu
 &\le\frac{25A^2}{4}e^{-2L}.
\end{split}
\]
After canceling the hyperbolic factors in \(P_\tau P_\eta\,d\nu\),
we set \(x=Lu\) and use \(2\cos s\cos t=\cos(s-t)+\cos(s+t)\) to obtain
\[
 \int P_\tau P_\eta\,d\nu
 =4H(L(\tau-\eta))+4H(L(\tau+\eta)).
\]
This proves \eqref{proc:all-frequency}, including zero arguments of \(H\).

Since \(H\) is even, the estimate following \eqref{sp:principal-variance}
gives \(|H(\xi)|\le D_F/\xi^2\) for \(\xi\ne0\). For the local frequencies,
\(L(\tau_b-\tau_c)=b-c\) and
\(L(\tau_b+\tau_c)=2L\tau_0+b+c\ge L\tau_0\) by \eqref{proc:positive}.
Applying the decay bound to the second term in \eqref{proc:all-frequency}
gives \eqref{proc:local-covariance}. For distinct fixed \(\tau,\eta>0\),
both \(\tau-\eta\) and \(\tau+\eta\) are nonzero, so
\eqref{proc:all-frequency} gives \(C_L(\tau,\eta)=O_{f,\tau,\eta}(L^{-2})\).
\end{proof}

\subsection{Finite-dimensional Wasserstein convergence}

\begin{proposition}\label{prop:fdd}
Fix \(b_1,\ldots,b_d\in I\), allowing repetitions, and set
\(\Sigma_{ij}=K_f(b_i,b_j)\). Along every deterministic sequence
\(L=L(g)\to\infty\) with \(L=o(\log g)\), the vectors
\((\mathsf X_{g,L}(b_i))_{i=1}^d\) and \((\mathsf Y_{g,L}(b_i))_{i=1}^d\)
converge in \(W_{1,2}\) to \(N_d(0,\Sigma)\).
The vector \((\mathsf Z_L(b_i))_{i=1}^d\) has the same limit as \(L\to\infty\).
For each of the processes \(\mathsf Y_{g,L}\) and \(\mathsf Z_L\),
all mixed moments of fixed order at \(b_1,\ldots,b_d\) converge to
the corresponding moments of \(N_d(0,\Sigma)\).
\end{proposition}

\begin{proof}
The probability measure
\begin{equation}\label{proc:spectral-measure}
 \mu_f(du)=4\sigma_f^{-2}uF(u)^2\,du,\qquad u>0,
\end{equation}
is supported on \([0,B]\). For real \(\theta_i\),
\[
 \theta^{\mathsf T}\Sigma\theta
 =\int\left|\sum_i\theta_i e^{ib_iu}\right|^2\,\mu_f(du)\ge0.
\]
Thus \(N_d(0,\Sigma)\) is the law of \(\Sigma^{1/2}\mathbf N\) for
\(\mathbf N\sim N_d(0,I_d)\), even when \(\Sigma\) is singular.

If the quadratic form vanishes, the exponential sum vanishes by
continuity on an open interval where the density of \(\mu_f\) is
positive. Grouping equal shifts and using analyticity and the
Vandermonde determinant, we obtain
\(\sum_{i:b_i=b}\theta_i=0\) for each distinct shift \(b\).
Conversely, these identities make the exponential sum and the
corresponding linear combinations of all three processes vanish
identically. In particular, \(\Sigma\) is positive definite for
distinct shifts.

Write \(\mathbf Y_{g,L}=(\mathsf Y_{g,L}(b_i))_i\) and
\(\mathbf Z_L=(\mathsf Z_L(b_i))_i\).
Fix \(\theta\), put \(D=A\|\theta\|_1/\sigma_f\), and set
\(v_L=\sigma_f^{-1}\sum_i\theta_iw_{b_i}\).
By linearity, \(\theta\cdot\mathbf Y_{g,L}=Z_g(v_L)\) and
\(\theta\cdot\mathbf Z_L=Z_P(v_L)\).
By \eqref{proc:derivatives} and \eqref{proc:budget} with \(j_i=0\),
\(v_L\) is supported in \((0,BL]\) and satisfies
\(|v_L|\le DA_L\) and \(\|v_L\|_\infty\le3D/2\).
For each fixed integer \(p\ge3\), the calculation in the proof of
\eqref{sp:higher} with envelope constant \(D\) gives
\begin{equation}\label{proc:higher-integrals}
 \int|v_L|^p\,d\nu
 \le\frac{D^p}{L^p}
 \left[I_p+\frac{\Gamma(p)}{2(p/2-1)^p}\right]
 =O_{p,D}(L^{-p}).
\end{equation}
For \(q=\theta^{\mathsf T}\Sigma\theta\),
\eqref{proc:local-covariance} also gives
\begin{equation}\label{proc:combination-variance}
 \left|\int v_L^2\,d\nu-q\right|\le\|\theta\|_1^2\delta_L .
\end{equation}
For each fixed integer \(m\ge1\), applying \eqref{prob:poisson-moments}
to \(m\) copies of \(v_L\) expresses \(\mathbb E[Z_P(v_L)^m]\) as a finite sum over partitions
without singleton blocks. By
\eqref{proc:higher-integrals}--\eqref{proc:combination-variance},
each block of size at least three contributes a factor tending to zero,
while each pair contributes a factor tending to \(q\).
Thus only pairings can contribute in the limit, and
\(\mathbb E[Z_P(v_L)^m]\to\mu_m(q)\), the \(m\)th moment of
\(N(0,q)\), where
\[
 \mu_{2r}(q)=\frac{(2r)!}{2^rr!}q^r,\qquad
 \mu_{2r+1}(q)=0,\qquad \mu_0(q)=1.
\]

Theorem~\ref{thm:centered}, applied to \(m\ge2\) copies of \(v_L\),
compares this Poisson moment with
\(\mathbb E_g[(\theta\cdot\mathbf Y_{g,L})^m]\).
The absolute difference is at most
\begin{equation}\label{proc:fixed-transfer}
 \frac{(3D/2)^m}{g}e^{2mBL}
 [C(m+1)(BL+1)]^{C(m+1)},
 \qquad g\ge[C(m+1)(BL+1)]^C .
\end{equation}
Since \(BL=o(\log g)\) and \(\|v_L\|_\infty\le3D/2\), for fixed
\(m\ge2\) the genus condition holds eventually and the error is at
most \(g^{-1+o(1)}\) by the observation after \eqref{prob:centered-bound}.
The moments of orders zero and one agree exactly. Thus
\(\mathbb E_g[(\theta\cdot\mathbf Y_{g,L})^m]\to\mu_m(q)\) for each fixed \(m\).

For \(q>0\), the method of moments gives convergence in distribution
of both projections to \(N(0,q)\), since the Gaussian law is determined
by its moments. For \(q=0\), both projections vanish identically by the cancellation
for equal shifts proved above.
The Cram\'er--Wold theorem therefore gives weak convergence of both
vectors to \(N_d(0,\Sigma)\).
For each fixed \(m\), polarization expresses every mixed moment of
total degree \(m\) as a finite linear combination of \(m\)th moments
of linear forms. The moment limits proved above therefore give the
asserted mixed-moment convergence for both vectors.

Since \(K_f(b,b)=1\), we have \(\operatorname{tr}\Sigma=d\) and
\[
 \mathbb E_g\|\mathbf Y_{g,L}\|_2^2\longrightarrow d,\qquad
 \mathbb E\|\mathbf Z_L\|_2^2\longrightarrow d .
\]
In the definition of \(W_{1,2}\), subtracting \(\phi(0)\) from a test
function \(\phi\) leaves the difference of expectations unchanged.
Let \(\pi_R\) be radial projection onto the closed Euclidean ball of
radius \(R>0\). On this ball the
\(1\)-Lipschitz functions vanishing at the origin form a compact family
in the uniform norm by Arzel\`a--Ascoli. Weak convergence applies to each
test composed with \(\pi_R\). Approximation by finite uniform nets
makes the convergence of expectations uniform over this family.
For any \(1\)-Lipschitz \(\phi\) on
\(\mathbb R^d\) and square-integrable vector \(V\),
\[
 |\mathbb E\phi(V)-\mathbb E\phi(\pi_R V)|
 \le\mathbb E(\|V\|_2-R)_+\le R^{-1}\mathbb E\|V\|_2^2.
\]
The second moments are uniformly bounded, so letting \(R\to\infty\)
after taking the limit on each ball proves the claim.

Evaluate \(\mathsf X_{g,L}\) and \(\mathsf Y_{g,L}\) on the same random surface.
Lemma~\ref{proc:restoration} with \(J=0\) gives
\[
 W_{1,2}\bigl(\mathcal L((\mathsf X_{g,L}(b_i))_i),
                  \mathcal L(\mathbf Y_{g,L})\bigr)
 \le\sqrt d\,\mathcal R(g,L)\longrightarrow0 .
\]
This proves the assertion for the original spectral vector.
\end{proof}

\paragraph{Fixed frequencies.}
For distinct fixed positive frequencies \(\omega_1,\ldots,\omega_d\),
\[
 \mathcal L((\mathsf X_{g,L,\omega_i})_{i=1}^d)\longrightarrow N_d(0,I_d)
 \quad\text{in }W_{1,2}
\]
along the deterministic sequences in Proposition~\ref{prop:fdd}.
By Lemma~\ref{proc:covariance}, the off-diagonal entries of the Poisson
covariance matrix tend to zero. On the diagonal, \(4H(0)=\sigma_f^2\)
and \eqref{proc:all-frequency} give
\[
 C_L(\omega_i,\omega_i)
 =1+\frac{4H(2L\omega_i)}{\sigma_f^2}+O_f(L^{-2})\longrightarrow1.
\]
Thus the covariance matrix tends to \(I_d\).

The shifts \(L(\omega_i-\tau_0)\) need not lie in \(I\).
For \(v_L=\sigma_f^{-1}\sum_i\theta_iw_{L,\omega_i}\), the uniform
bounds in \eqref{sp:envelopes} and the cutoff give
\(|v_L|\le DA_L\) with \(D=A\|\theta\|_1/\sigma_f\).
Thus \eqref{proc:higher-integrals} and \eqref{proc:fixed-transfer}
still apply. In place of \eqref{proc:combination-variance} we have
\(\int v_L^2\,d\nu\to\|\theta\|_2^2\) by the covariance limit above.
The proof of Proposition~\ref{prop:fdd} therefore gives the stated
limit for the simple-geodesic vector.
The majorants in the proof of Lemma~\ref{proc:restoration} for \(J=0\) bound the
errors in all coordinates on the same surface. After centering and
normalization we obtain
\[
 \mathbb E_g\left\|(\mathsf X_{g,L,\omega_i})_i
       -(Z_g(w_{L,\omega_i})/\sigma_f)_i\right\|_2
 \le\sqrt d\,\mathcal R(g,L)\longrightarrow0 .
\]
The triangle inequality gives the claimed joint convergence.

\subsection{Derivative estimates and tightness}

We use \eqref{proc:derivative-L2} at orders zero and one to bound the
second moments of the supremum norm and the \(L^2\) norm of the derivative.
The derivative estimate \eqref{proc:energy} controls the interpolation
error in \eqref{proc:grid-comparison}. Together with the second moment
bound at \(b=0\), it also gives tightness in \(C(I)\).

Let \(C>1\) be the constant in Theorem~\ref{thm:centered}, and define
\begin{align}
 \mathcal E_2(g,L)&=\frac9{4g}e^{4BL}[3C(BL+1)]^{3C},\nonumber\\
 \mathcal S(g,L)&=\frac5{4L^2}+\frac{B^2}{4}+\mathcal E_2(g,L),
 &\alpha_f&=\frac A{\sigma_f}.
 \label{proc:S}
\end{align}
Taking \(k=2\) and \(v=A_L\) in \eqref{prob:integrated-powers}
with envelope constant \(1\) gives
\(\int A_L^2\,d\nu\le5/(4L^2)+B^2/4\).
Let \(D\ge0\) and let \(v\) be a real measurable weight with \(|v|\le DA_L\).
Applying Theorem~\ref{thm:centered} to two copies of \(v\) with \(R=BL\)
and using \(\operatorname{Var}Z_P(v)=\int v^2\,d\nu\) gives
\begin{equation}\label{proc:variance-class}
 \operatorname{Var}_gY_g(v)\le D^2\mathcal S(g,L)
 \qquad\text{if }
 g\ge[3C(BL+1)]^C .
\end{equation}
The factor \(9/4\) follows from \(\|A_L\|_\infty\le3/2\).
Differentiating under the expectation gives \(\mathsf Y_{g,L}^{(j)}(b)=Z_g(w_b^{(j)}/\sigma_f)\) for every
integer \(j\ge0\). By \eqref{proc:derivatives} we can take
\(D=\alpha_f B^j\) in \eqref{proc:variance-class} to obtain,
under the same genus condition,
\begin{equation}\label{proc:derivative-L2}
 \sup_{b\in I}\mathbb E_g|\mathsf Y_{g,L}^{(j)}(b)|^2
 \le\alpha_f^2B^{2j}\mathcal S(g,L).
\end{equation}
Along the sequences in Theorem~\ref{thm:process}, the genus condition
in \eqref{proc:variance-class} holds eventually. Since
\(\log\mathcal E_2=-\log g+4BL+O(\log(L+1))=-\log g+o(\log g)\),
for all sufficiently large \(g\) we have
\begin{equation}\label{proc:S-star}
 \mathcal S(g,L)\le\mathcal S_*:=\frac5{16}+\frac{B^2}{4}+1 .
\end{equation}

\begin{proposition}\label{prop:tightness}
For \(u\in C^1(I)\), put \(\mathcal H(u)=\int_I|u'(t)|^2\,dt\).
If \(g\ge[3C(BL+1)]^C\), then
\begin{align}
 \mathbb E_g\mathcal H(\mathsf Y_{g,L})
 &\le2M\alpha_f^2B^2\mathcal S(g,L),\label{proc:energy}\\
 \mathbb E_g\|\mathsf Y_{g,L}\|_\infty^2
 &\le2\alpha_f^2\mathcal S(g,L)(1+2M^2B^2).
 \label{proc:sup-L2}
\end{align}
For \(\mathsf Z_L\), the same bounds hold with
\(\mathcal S^\Pi(L)=5/(4L^2)+B^2/4\) in place of \(\mathcal S(g,L)\),
without a genus condition.
The laws of \(\mathsf Y_{g,L}\) are tight in \(C(I)\) along every
deterministic sequence in Theorem~\ref{thm:process}.
\end{proposition}

\begin{proof}
Tonelli's theorem and \eqref{proc:derivative-L2} at \(j=1\) prove
\eqref{proc:energy}. Cauchy--Schwarz gives the pathwise inequalities
\[
 |u(b)-u(c)|\le |b-c|^{1/2}\mathcal H(u)^{1/2},
 \qquad
 \|u\|_\infty\le |u(0)|+\sqrt M\,\mathcal H(u)^{1/2}.
\]
To obtain \eqref{proc:sup-L2}, square the second inequality and use
\((a+b)^2\le2a^2+2b^2\), \eqref{proc:derivative-L2} at \(j=0\)
and \eqref{proc:energy}. For \(R>0\), the set of paths \(u\in C(I)\)
satisfying \(|u(0)|\le R\) and
\(|u(b)-u(c)|\le R|b-c|^{1/2}\) for all \(b,c\in I\) is compact by
Arzel\`a--Ascoli. The first inequality and Markov's inequality bound the
probability of its complement by
\(R^{-2}\alpha_f^2\mathcal S(g,L)(1+2MB^2)\).
Together with \eqref{proc:S-star}, this proves tightness for all
sufficiently large \(g\). The finitely many initial laws are tight
since \(C(I)\) is Polish. For \(\mathsf Z_L\), the Poisson isometry gives
\(\mathbb E|\mathsf Z_L^{(j)}(b)|^2
=\sigma_f^{-2}\int|w_b^{(j)}|^2\,d\nu\).
By \eqref{proc:derivatives} and \eqref{prob:integrated-powers},
the argument applies with \(\mathcal S^\Pi(L)\) in place of
\(\mathcal S(g,L)\).
\end{proof}

\subsection{Construction of the limiting Gaussian process}

Let \(\mu_f\) be the probability measure in \eqref{proc:spectral-measure} and put
\(m_2=\int u^2\,\mu_f(du)\le B^2\).
On the real Hilbert space \(\mathcal H_f=L^2(\mu_f)\oplus L^2(\mu_f)\),
let \(\mathcal W\) be an isonormal Gaussian process. We construct it
by mapping an orthonormal basis to independent standard normal
variables and extending by linearity and continuity in \(L^2(\Omega)\).
Thus
\(\mathbb E[\mathcal W(p)\mathcal W(q)]=\langle p,q\rangle\).
For background on Gaussian fields, see \cite[Appendix~B.5]{LP17}.

For \(b\in\mathbb R\), put \(q_b(u)=(\cos(bu),\sin(bu))\).
Then \(\langle q_b,q_c\rangle=\int\cos((b-c)u)\,\mu_f(du)=K_f(b,c)\).
The process \(b\mapsto\mathcal W(q_b)\) therefore has the required
covariance. We construct a smooth modification by expanding \(q_b\)
at \(b=0\).
For \(n\ge0\), put \(p_n=\left.\partial_b^n q_b\right|_{b=0}\), so that
\(p_n(u)=(u^n\cos(n\pi/2),u^n\sin(n\pi/2))\). Set
\[
 \xi_n=\mathcal W(p_n),\qquad
 \mathsf G(b)=\sum_{n=0}^\infty\frac{\xi_nb^n}{n!}.
\]
The coefficients \(\xi_n\) are jointly Gaussian and satisfy
\(\mathbb E|\xi_n|\le\|\xi_n\|_2=\|p_n\|_{\mathcal H_f}\le B^n\).
For every radius \(R>0\) and integer \(j\ge0\),
\[
 \mathbb E\sum_{n\ge j}
 \frac{|\xi_n|R^{n-j}}{(n-j)!}\le B^je^{BR}<\infty .
\]
Intersecting the resulting full-measure events over integer radii and
orders shows that the series and every derivative series converge
uniformly on compact intervals almost surely. Define the process to be
zero on the exceptional null set. Its paths are smooth. The partial sums
are measurable as \(C(I)\)-valued random elements and converge uniformly
almost surely, so \(\mathsf G|_I\) is measurable.

For each fixed \(b\), the Taylor series for \(q_b\) and \(\partial_bq_b\)
converge in \(\mathcal H_f\). Applying the isometry \(\mathcal W\)
gives \(L^2(\Omega)\) limits that agree with the almost sure limits above
by uniqueness of limits in probability. Thus
\[
 \mathsf G(b)=\mathcal W(q_b),\qquad
 \mathsf G'(b)=\mathcal W(-u\sin(bu),u\cos(bu)).
\]
The first identity shows that \(\mathsf G\) is a centered Gaussian process
with covariance \(K_f\). It is stationary since \(K_f(b,c)\) depends only on \(b-c\).
The derivative has variance \(m_2\) at every \(b\).
On \(I\), Tonelli's theorem and the supremum bound in the proof of
Proposition~\ref{prop:tightness} give
\begin{equation}\label{proc:Gaussian-energy}
 \mathbb E|\mathsf G(0)|^2=1,\qquad
 \mathbb E\mathcal H(\mathsf G)=2Mm_2,\qquad
 \mathbb E\|\mathsf G\|_\infty^2\le2(1+2M^2B^2).
\end{equation}

\subsection{Passage from fixed grids to the spectral process}

\begin{proof}[Proof of Theorem~\ref{thm:process}]
For a finite grid \(-M=t_0<\cdots<t_N=M\) of mesh at most \(h\), let
\(P_hu=(u(t_0),\ldots,u(t_N))\), and let \(J_h\) denote piecewise linear
interpolation. For an absolutely continuous \(u\) with square-integrable
derivative,
\begin{equation}\label{proc:interpolation}
 \|u-J_hP_hu\|_\infty\le\frac{\sqrt h}{2}\|u'\|_{L^2(I)} .
\end{equation}
Indeed, on an interval \([a,b]\) of length \(\ell\), at
\(x=a+\lambda\ell\), the error is
\[
 (1-\lambda)\int_a^x u'(s)\,ds-\lambda\int_x^b u'(s)\,ds .
\]
The coefficient function in this integral has squared \(L^2\) norm
\(\ell\lambda(1-\lambda)\le\ell/4\), proving the claimed constant.
For a random \(C^1\) path \(U\) with \(\mathbb E\mathcal H(U)<\infty\),
\eqref{proc:interpolation} and Cauchy--Schwarz give
\[
 \mathbb E\|U-J_hP_hU\|_\infty\le\tfrac12\sqrt{h\,\mathbb E\mathcal H(U)}.
\]
Since \(\|J_hv\|_\infty\le\|v\|_\infty\le\|v\|_2\), the map \(J_h\)
is \(1\)-Lipschitz from Euclidean space to \(C(I)\).
Thus the distance between the interpolated laws is at most the
\(W_{1,2}\) distance between the grid laws.

Assume now that \(g\ge[3C(BL+1)]^C\), as in \eqref{proc:variance-class}.
For \(\mathsf Y_{g,L}\) and \(\mathsf G|_I\), the triangle inequality
together with \eqref{proc:energy} and \eqref{proc:Gaussian-energy} gives
\begin{align}
 W_{1,\infty}(\mathcal L(\mathsf Y_{g,L}),\mathcal L(\mathsf G|_I))
 &\le \frac{\sqrt{2Mh}}2
       \{\alpha_fB\sqrt{\mathcal S(g,L)}+\sqrt{m_2}\}\nonumber\\
 &\quad+
 W_{1,2}(\mathcal L(P_h\mathsf Y_{g,L}),\mathcal L(P_h\mathsf G)).
 \label{proc:grid-comparison}
\end{align}
All laws have finite first moments by
\eqref{proc:sup-L2} and \eqref{proc:Gaussian-energy}.
Along the prescribed sequence the genus condition holds eventually.
For each fixed grid, \(P_h\mathsf G\) is centered Gaussian with
covariance matrix \((K_f(t_i,t_j))_{i,j=0}^N\).
Thus the last term in \eqref{proc:grid-comparison} tends to zero by
Proposition~\ref{prop:fdd}. By \eqref{proc:S-star} the first term is
eventually \(O(\sqrt h)\) uniformly in the grid. Letting \(h\downarrow0\)
now gives
\[
 W_{1,\infty}(\mathcal L(\mathsf Y_{g,L}),\mathcal L(\mathsf G|_I))
 \longrightarrow0 .
\]
For \(\mathsf Z_L\), replace \(\mathcal S(g,L)\) by \(\mathcal S^\Pi(L)\)
in \eqref{proc:grid-comparison} and let \(L\to\infty\) on each fixed
grid before letting \(h\downarrow0\). No genus condition is needed.

Finally, under the hypotheses of Lemma~\ref{proc:restoration},
\eqref{proc:CJ-restoration} with \(J=0\) and the triangle inequality give
\begin{equation}\label{proc:full-comparison}
 W_{1,\infty}(\mathcal L(\mathsf X_{g,L}),\mathcal L(\mathsf G|_I))
 \le\mathcal R(g,L)
 +W_{1,\infty}(\mathcal L(\mathsf Y_{g,L}),\mathcal L(\mathsf G|_I)).
\end{equation}
For \(K=1\) and \(\epsilon=1/2\), Lemma~\ref{proc:restoration}
gives \(\mathcal R(g,L)\to0\) along the prescribed sequence.
The second term tends to zero by the preceding argument.
This proves \eqref{eq:main-process}.
\end{proof}

Since \(u\mapsto\|u\|_\infty\) is \(1\)-Lipschitz on \(C(I)\),
\eqref{eq:main-process} implies
\[
 \mathbb E_g\|\mathsf X_{g,L}\|_\infty
 \longrightarrow\mathbb E\|\mathsf G|_I\|_\infty .
\]


\section*{Declaration of AI use}
\addcontentsline{toc}{section}{Declaration of AI use}

The author used ChatGPT (OpenAI), Gemini (Google), and Kimi K3.1 Pro (Moonshot AI) in developing and reviewing mathematical arguments, revising the exposition, and performing computational checks of selected estimates.



\end{document}